\documentclass[a4paper,12pt]{article}
\providecommand{\MR}{\relax\ifhmode\unskip\space\fi MR }

\usepackage[dvipsnames]{xcolor}
\usepackage{amsthm}
\usepackage{amssymb}
\usepackage{amsmath}
\usepackage{thm-restate}
\usepackage{tikz}
\usepackage{setspace}
\usepackage{subcaption}
\usepackage[figuresright]{rotating}
\usetikzlibrary{backgrounds}
\usepackage{blindtext}
\usepackage{hyperref}
\newtheorem{theorem}{Theorem}
\newtheorem{conjecture}{Conjecture}

\usepackage{float}
\usepackage{xcolor}

\author{Fábio Botler$^a$ \and  Wanderson Lomenha$^b$}
        
\date{$^a$ Instituto de Matemática, Estatística e Ciência da Computação, Universidade de São Paulo, Brazil\\
\smallskip
$^b$ Programa de Engenharia de Sistemas e Computação, COPPE, Universidade Federal do Rio de Janeiro, Brazil
}

\title{Locally irregular coloring of some cubic graphs\thanks{
F. Botler is supported by CNPq (proc.~305880/2026-8), by USP Programa de Apoio a Novos Docentes (Proc.~22.1.09345.01.2),
and FAPESP (proc.~2024/14906-6 and proc.~2023/03167-5); 
W. Lomenha is supported by FAPERJ (proc.~201.575/2023). 
This study was financed in part by the Coordenação de Aperfeiçoamento de Pessoal de Nível Superior, Brasil (CAPES), Finance Code 001. 
CNPq is the National Council for Scientific and Technological Development. 
USP is the São Paulo University.
FAPESP is the São Paulo Research Foundation.
FAPERJ is the Rio de Janeiro Research Foundation. }
}

\begin{document}

\maketitle

\begin{abstract}
    We say that a graph \(G\) is \emph{locally irregular} if for each edge \(xy\in E(G)\) we have \(d(x) \neq d(y)\). 
    Given a $k$-coloring $c\colon E(G) \rightarrow \{1,\ldots,k\}$ of $E(G)$, 
    we say that $c$ is \emph{locally irregular} if each color class induces a locally irregular subgraph of \(G\). 
    The \emph{locally irregular chromatic index} of \(G\) is the minimum $k$ for which $G$ admits a locally irregular $k$-edge coloring. 
    In 2022, Sedlar and {\v{S}}krekovski
    conjectured that, except for one special graph,
    every graph has locally irregular chromatic index at most~\(3\).
    In this paper, we show that the Sedlar--{\v{S}}krekovski Conjecture
    holds for
    (a) cubic graphs that contain an independent set whose removal yields
    a \(2\)-regular graph; and, additionally,
    for (b) some families of snarks.

\end{abstract}

\section{Introduction}

In this paper, we consider only finite, undirected graphs without loops or multiple edges. 
The terminology and notation used here are standard, and for definitions not given here, 
we refer the reader to~\cite{bondy2008graph}.
A \emph{locally irregular graph} is a graph in which adjacent vertices have distinct degrees;
and, given a positive integer \(k\), 
a \emph{locally irregular $k$-edge coloring} (or \emph{$k$LI}-coloring for short) of a graph $G$ is a coloring of $E(G)$ with \(k\) colors, such that each color class induces a locally irregular subgraph.
We say that $G$ is \emph{decomposable} if it admits a $kLI$-coloring for some~\(k\). 
In particular, a path of length \(2\), denoted by \(P_2\), is a locally irregular graph.
Hence, a partition of the edges of a graph \(G\) into copies of \(P_2\) 
is a special \(kLI\)-coloring, which we call a \emph{\(P_2\)-decomposition}.
It is a simple exercise to show that
a connected graph \(G\) admits a \(P_2\)-decomposition 
if and only if \(G\) has an even number of edges
(see, e.g.,~\cite{junger1985partitioning}).

On the other hand, not all graphs are decomposable. 
In 2015, Baudon, Bensmail, Przyby{\l}o, and Wo{\'z}niak~\cite{baudon2015decomposing} showed that $G$ is non-decomposable if and only if $G$ is a path with odd length, a cycle with odd length, 
or can be obtained from the triangle by repeatedly 
(i) picking a vertex \(v\) of degree 2 in a triangle; and
(ii) adding either an path with even length, or an path with odd length and a triangle at one of its ends by identifying its vertex of degree 1 and \(v\).
Note that all graphs that are not decomposable are subcubic.
Given a decomposable graph $G$, the \emph{irregular chromatic index} of $G$, denoted by $\chi'_{irr}(G)$, is the smallest number $k$ for which $G$ admits a $kLI$-coloring. 

Locally irregular edge colorings were introduced by Baudon, Bensmail, Przyby{\l}o and Wo{\'z}niak in 2015~\cite{baudon2015decomposing}, motivated by the neighbour sum distinguishing coloring problem, which, 
in turn, was introduced by Karo{\'n}ski, {\L}uczak and Thomason~\cite{karonski2004edge} as follows.
Given a graph \(G\) and an edge coloring $c\colon E(G) \to \{1,2,\dots,k\}$ of \(G\), let $S_c(v) = \sum_{u \in N(v)} c(uv)$ be the sum of the colors of all edges incident to a vertex $v$. 
If $S_c(u) \neq S_c(v)$ for every \(uv\in E(G)\),
then $c$ is called a \emph{neighbour sum distinguishing} coloring, or \emph{$kNSD$-coloring}. Karo{\'n}ski, {\L}uczak and Thomason~\cite{karonski2004edge}
conjectured that every graph that does not contain a component isomorphic to \(K_2\)
admits a $3NSD$-coloring.
This conjecture is known as the \emph{1-2-3 Conjecture},
and was recently proved by Keusch~\cite{keusch2024solution}.
As observed by Baudon et al.~\cite{baudon2015decomposing}
if $G$ is a regular graph, then its $2NSD$-colorings are precisely its $2LI$-colorings. 
However, this equivalence does not hold for $k$-edge colorings with $k \geq 3$,
as shown by $C_5$, which admits a $3NSD$-coloring, but does not admit a $3LI$-coloring.

\begin{figure}[h]
		\begin{center}
			\begin{tikzpicture}
			[scale=0.6,auto=left]   
			\tikzstyle{every node}=[circle, draw, fill=none,
			inner sep=2.3pt, minimum width=2.3pt]
			
			\node  (a) at (2.6178,4.78757) {}; 
			\node  (b) at (1.04379,3.21438) {}; 
			\node  (c) at (3.187,2.6371) {}; 
			\node  (d) at (1.04543,2.06445) {};
            \node  (e) at (2.61512,0.49436) {};
            \node  (f) at (5.74199,2.64603) {}; 
			\node  (g) at (6.31741,4.77608) {}; 
			\node  (h) at (7.88778,3.21304) {}; 
			\node  (i) at (7.88829,2.06026) {};
            \node  (j) at (6.32207,0.49454) {};

			\draw (a) -- (b);
            \draw (a) -- (c);
            \draw (b) -- (c);
            \draw (c) -- (d);
            \draw (c) -- (e);
            \draw (d) -- (e);
            \draw (f) -- (g);
            \draw (f) -- (h);
            \draw (g) -- (h);
            \draw (f) -- (i);
            \draw (f) -- (j);
            \draw (i) -- (j);
            \draw (c) -- (f);

			\end{tikzpicture}   
		\end{center}
		\caption{A graph with irregular chromatic index 4.} 
		\label{fig:cactusgraph}
	\end{figure}
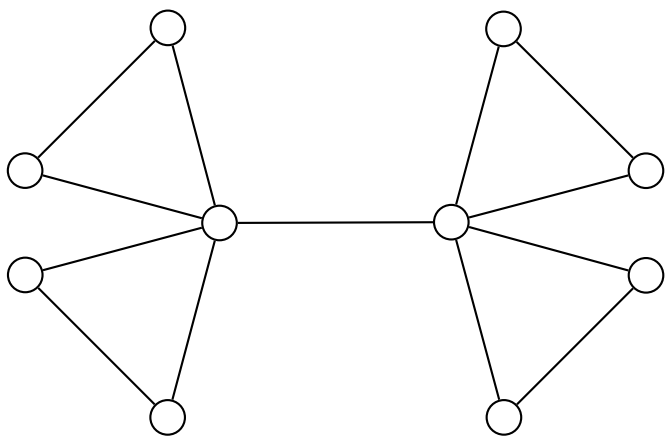

Baudon et al.~\cite{baudon2015decomposing} conjectured that every decomposable graph has an irregular chromatic index at most \(3\).
However, Sedlar and {\v{S}}krekovski~\cite{sedlar2021remarks} recently found a graph \(H\) for which \(\chi'_{irr}(H) = 4\) (see Figure~\ref{fig:cactusgraph}).
In particular, $H$ is a cactus, and they proposed the following revised conjecture.

\begin{conjecture}[Sedlar and {\v{S}}krekovski, 2021]\label{conj:locallyirregular}
If \(G\) is a connected decomposable graph not isomorphic to $H$, 
then $\chi'_{irr}(G) \leq 3$.
\end{conjecture}

Conjecture~\ref{conj:locallyirregular} 
was verified for some classes of graphs.
It is another simple exercise to verify it
for even paths, even cycles, complete graphs, complete bipartite graphs, and trees (see, e.g.,~\cite{baudon2015decomposing}).
Baudon, Bensmail, Przyby{\l}o and Wo{\'z}niak
verified it additionally for the hypercube 
and for $k$-regular graphs when $k \geq 10^7$~\cite{baudon2015decomposing}. 
Conjecture~\ref{conj:locallyirregular} has been further verified for split graphs~\cite{lintzmayer2021decomposing}, powers of cycles $C_n^k$~\cite{pereira2021decomposiccao}, 
decomposable claw-free graphs with maximum degree $3$, 
ring permutations, generalized Petersen graphs~\cite{luvzar2023locally}, 
and graphs with large minimum degree (more specifically, graphs with minimum degree at least $10^{10}$)~\cite{przybylo2015decomposing}.

In another direction, some results present upper bounds on the irregular chromatic index of graphs,
giving support to Conjecture~\ref{conj:locallyirregular}.
In 2018, Lu{\v{z}}ar, Przyby{\l}o and Sot{\'a}k~\cite{luvzar2018new} 
proved that for every graph \(G\), we have \(\chi'_{irr}(G) \leq 220\),
and, if \(G\) is bipartite, then \(\chi'_{irr}(G) \leq 7\).
In 2020, Bensmail, Dross and Nisse~\cite{bensmail2020decomposing} proved that \(\chi'_{irr}(G) \leq 3k+1\) 
for every \(k\)-degenerate graph \(G\);
and in 2024, Przyby{\l}o~\cite{przybylo2024decomposability} proved that \(\chi'_{irr}(G) \leq 4\)
for every regular graph \(G\) with sufficiently large degree
(more specifically, for \(k\)-regular graphs with $k\geq 54000$).
In the special case of subcubic graphs, Lu{\v{z}}ar, Przyby{\l}o and Sot{\'a}k~\cite{luvzar2018new}
proved that \(\chi'_{irr}(G) \leq 4\)
for every decomposable subcubic graph \(G\).

In this work, we take a step forward to prove Conjecture~\ref{conj:locallyirregular} for cubic graphs 
as follows. 
We verify Conjecture~\ref{conj:locallyirregular} 
for every cubic graph \(G\) that contains an independent set $I$ for which $G - I$ is $2$-regular (Theorem~\ref{theorem:disjointcycleslocallyirregularcoloring}).
Moreover, 
we show that two colors suffice for several families of snarks, namely, 
flower snarks (Theorem~\ref{theorem:flowersnark2LI}); 
Goldberg snarks (Theorem~\ref{theorem:goldbergsnark2LI}); 
Loupekine snarks (Theorem~\ref{theorem:loupekinesnark2LI}); 
and Blanusa 1 and 2 snarks (Theorems~\ref{theorem:blanusa1snark2LI} and \ref{theorem:blanusa2snark2LI}). 

\section{Cubic graphs containing a special independent set}
\label{section:cubic graphs}

Let \(G\) be a cubic graph and \(I\) be a maximal independent set of $G$.
Let $G' = G - I$ be the graph obtained from $G$ by removing the vertices in $I$,
and note that \(G'\) has maximum degree at most $2$,
otherwise some vertex of \(G'\) has no neighbor in \(I\),
which is a contradiction to the maximality of \(I\).
This implies that $G'$ consists of vertex-disjoint paths, cycles, and isolated vertices.
In this section, we verify Conjecture~\ref{conj:locallyirregular} in the case where $G'$ is a $2$-regular graph, i.e., for cubic graphs $G$ that contain an independent set $I$ for which $G - I$ is a set of vertex-disjoint cycles. For that, we first define a few concepts.

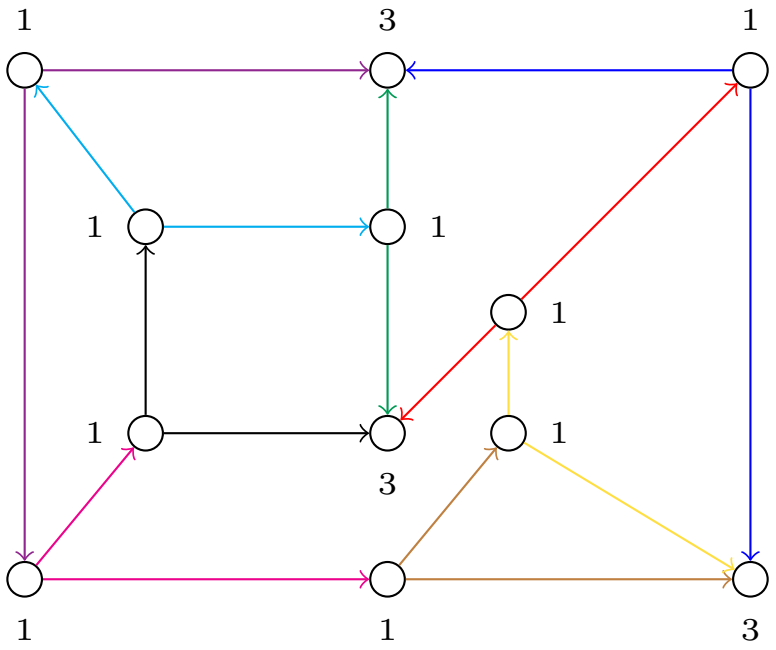
\begin{figure}[h]
  	\begin{center}
  		\begin{tikzpicture}
  		[scale=0.8,auto=left]   
  		\tikzstyle{every node}=[circle, draw, fill=none,
  		inner sep=2.3pt, minimum width=2.3pt]
  		
  		\node[label=below:\tiny $3$]  (a) at (7,3.79273) {}; 
  		\node[label=left:\tiny $1$]  (b) at (2,5) {};
  		\node[label=below:\tiny $3$]  (c) at (4,5) {};
  		\node[label=above:\tiny $3$]  (d) at (4,8) {};
  		\node[label=left:\tiny $1$]  (e) at (2,6.70669) {};
  		\node[label=right:\tiny $1$]  (f) at (5,5) {};
  		\node[label=above:\tiny $1$]  (g) at ((7,8) {};
  		\node[label=below:\tiny $1$]  (h) at (1,3.79273) {};
  		\node[label=below:\tiny $1$]  (i) at (4,3.79273) {};
  		\node[label=above:\tiny $1$]  (j) at (1,8) {};
  		\node[label=right:\tiny $1$]  (k) at (5,6) {};
  		\node[label=right:\tiny $1$]  (l) at (4,6.70669) {};

  		\draw[brown, <-] (a) -- (i);
  		\draw[Goldenrod, <-] (a) -- (f);
  		\draw[blue, <-] (a) -- (g);
  		\draw[->] (b) -- (e);
  		\draw[->] (b) -- (c);
  		\draw[magenta, <-] (b) -- (h);
  		\draw[ForestGreen, <-] (c) -- (l);
  		\draw[red, <-] (c) -- (k);
  		\draw[ForestGreen, <-] (d) -- (l);
  		\draw[Plum, <-] (d) -- (j);
  		\draw[blue, <-] (d) -- (g);
  		\draw[cyan, ->] (e) -- (j);
  		\draw[cyan, ->] (e) -- (l);
  		\draw[Goldenrod, ->] (f) -- (k);
  		\draw[brown, <-] (f) -- (i);
  		\draw[red, <-] (g) -- (k);
  		\draw[Plum, <-] (h) -- (j);
  		\draw[magenta, ->] (h) -- (i);
  			
  		\foreach \from/\to in {} 
  		\draw (\from) -- (\to);
  		\end{tikzpicture}   
  	\end{center}
  	\caption{A cubic graph with a $P_2$-decomposition $\mathcal{P}$ and its corresponding $\mathcal{P}$-orientation. 
   Each path in $\mathcal{P}$ is colored with a different color;
   the label of each vertex shows its indegree.}
  	\label{3rgraph}
  \end{figure}

Let \(\mathcal{P}\) be a $P_2$-decomposition of a cubic graph \(G\), 
and let \(v\in V(G)\).
We denote by $\mathcal{P}(v)$ the number of paths $P \in \mathcal{P}$ 
for which $d_P(v) = 1$.
Given $i\in \{1,3\}$, we denote by $V_i^{\mathcal{P}}$  the set of vertices $v$ of $G$ for which $\mathcal{P}(v) = i$,
and by $E_i^{\mathcal{P}}$ the set of edges incident to the vertices of $V_i^{\mathcal{P}}$. 
Finally, a \emph{$\mathcal{P}$-orientation} of $G$ is an orientation of the edges of $G$ in which each path $P \in \mathcal{P}$ is oriented from its central vertex to its leaves.
Note that, by the definition of $\mathcal{P}$-orientation, 
$G$ has no vertices with outdegree 1 or 3 (see Figure~\ref{3rgraph}).

We observe that since a cubic graph on $n$ vertices has $3n/2$ edges,
it has an even number of edges and, consequently, admits a \(P_2\)-decomposition 
if and only if $n\equiv 0 \pmod{4}$.

In what follows, we prove the main result of this section. 
For that, we use proper edge colorings: 
A \emph{proper $k$-edge coloring} of a graph $G$ is a coloring of the edges of \(G\) with \(k\) colors in which each color class induces a matching.

\begin{theorem}\label{theorem:disjointcycleslocallyirregularcoloring}
If $G$ is a cubic graph that contains an independent set \(I\)
for which \(G - I\) is a \(2\)-regular graph, then $\chi'_{irr}(G) \leq 3$.
\end{theorem}

\begin{proof}
Let \(G\) and \(I\) be as in the statement, and put \(G' = G - I\).
We define a \(P_2\)-decomposition of \(G\) as follows.
For each vertex \(u\) of \(G'\), denote by \(u^*\), the unique neighbor of \(u\) in \(I\).
We orient each cycle in \(G'\) in a cyclic manner,
and for each vertex \(u \in V(G')\) we denote by \(u^+\) its outneighbor,
and put \(P_u = u^+uu^*\).
Therefore \(\mathcal{P} = \{P_u : u\in V(G')\}\) is a \(P_2\)-decomposition of \(G\).
In particular we have \(V_1^{\mathcal{P}} = V(G')\) and \(V_3^{\mathcal{P}} = I\).

Now, given a cycle $C \in G'$, we partition the set of vertices of $C$ into pairs and at most one triple of consecutive vertices (when \(C\) is an odd cycle).
Let $H$ be the multigraph obtained from $G - E(G')$ by  identifying the vertices in the same pair or triple while keeping parallel edges (see Figure~\ref{reductionexample}). 
Note that every path in $\mathcal{P}$ has exactly one edge in $H$.
In particular, $H$ is a bipartite graph with maximum degree exactly 3.
It is not hard to prove that $G$ admits a proper edge-coloring $c$ with three colors. 

    \begin{figure}[h]
    \begin{center}
        \begin{tikzpicture}
        [scale=0.95,auto=left]   
        \tikzstyle{every node}=[circle, draw, fill=none,
        inner sep=2pt, minimum width=2pt]
        
        
        \node[fill = white]  (a) at (1.25935,2.32445) {}; 
            \node[fill = white]  (b) at (0.79731,1.34354) {}; 
            \node[fill = white]  (c) at (1.71623,1.34763) {}; 
            \node[fill = white]  (d) at (3.3748,2.31399) {}; 
            \node[fill = white]  (e) at (4.33475,2.30426) {}; 
            \node[fill = white]  (f) at (3.37843,1.34796) {}; 
            \node[fill = white]  (g) at (4.33139,1.34928) {}; 
            \node[fill = red]  (h) at (2.39342,3.00315) {}; 
            \node[fill = red]  (i) at (2.39159,0.64689) {}; 
            \node[draw = none, fill = none]  (j) at (0.31528,0.93137) {}; 
    
    
            \node[fill = red]  (k) at (7.44993,3.02809) {}; 
            \node[fill = white]  (l) at (6.26,1.84) {}; 
            \node[fill = white]  (m) at (8.9017,2.33566) {}; 
            \node[fill = white]  (n) at (8.91723,1.35793) {}; 
            \node[fill = red]  (o) at (7.45195,0.6752) {}; 
    
    
            \node[draw = none, fill = none]  (p) at (10.7471,0.91552) {}; 
            \node[fill = white]  (q) at (11.22878,1.33015) {}; 
            \node[fill = white]  (r) at (12.15232,1.33205) {}; 
            \node[fill = white]  (s) at (11.69009,2.30573) {}; 
            \node[fill = red]  (t) at (12.83028,2.98339) {}; 
            \node[fill = white]  (u) at (13.80697,2.28868) {}; 
            \node[fill = white]  (v) at (14.77193,2.28678) {}; 
            \node[fill = white]  (w) at (14.76613,1.32851) {}; 
            \node[fill = white]  (z) at (13.81229,1.33165) {}; 
            \node[fill = red]  (a1) at (12.82645,0.6343) {}; 
    
            \node[draw = none, fill = none]  (b1) at (4.97793,1.84536) {};
            \node[draw = none, fill = none]  (c1) at (5.53424,1.84536) {};
            \node[draw = none, fill = none]  (d1) at (9.64496,1.83709) {};
            \node[draw = none, fill = none]  (e1) at (10.21741,1.83709) {};
    
        \draw[blue] (k) to [bend right=30] (m);
            \draw[red] (m) to [bend right=30] (k);
    
            \draw[red] (o) to [bend right=30] (n);
            \draw[green] (n) to [bend right=30] (o);
    
            \draw[green] (l) -- (k);
            \draw[blue] (l) -- (o);

            \draw[dashed] (j) -- (b);
            \draw[dashed] (p) -- (q);

        \foreach \from/\to in {a/b,a/c,b/c,a/h,c/i,d/h,d/e,d/f,e/g,e/h,f/g,f/i,g/i} 
        \draw (\from) -- (\to);
    
            \draw[->] (b1) -- (c1);
            \draw[->] (d1) -- (e1);
            
            \draw[green] (q) -- (s);
            \draw[] (q) -- (r);
            \draw[blue] (r) -- (s);
            \draw[blue] (r) -- (a1);
            \draw[green] (s) -- (t);
            \draw[blue] (t) -- (u);
            \draw[red] (t) -- (v);
            \draw[red] (v) -- (u);
            \draw[red] (v) -- (w);
            \draw[green] (w) -- (z);
            \draw[red] (w) -- (a1);
            \draw[blue] (u) -- (z);
            \draw[green] (z) -- (a1);

        \pgfonlayer{background}
            \fill[color=yellow!60] (1.16869,2.27393) -- (1.62739,1.29829) -- (1.8,1.4) -- (1.34343,2.37222) -- cycle;

            \fill[color=yellow!60] (1.2,2.4) -- (0.69638,1.39009) -- (0.90314,1.31167) -- (1.35943,2.2599) -- cycle;

            \fill[color=yellow!60] (0.79587,1.2397) -- (1.71435,1.24394) --(1.60829,1.46667) -- (0.82132,1.45819) -- cycle;

            \fill[color=yellow!60] (3.36759,2.198) -- (4.35092,2.198) -- (4.33164,2.41491) -- (3.37081,2.41813) -- cycle;

            \fill[color=yellow!60] (3.37069,1.25469) -- (4.32764,1.25595) -- (4.3377,1.45086) -- (3.36817,1.45086) -- cycle;

            \fill[color=yellow!60,rounded corners=5pt] (6.01,1.59) -- (6.51,1.59) -- (6.51,2.09) -- (6.01,2.09) -- cycle;

            \fill[color=yellow!60,rounded corners=5pt] (8.6517,2.08566) -- (9.1517,2.08566) -- (9.1517,2.58566) -- (8.6517,2.58566) -- cycle;
            
            \fill[color=yellow!60,rounded corners=5pt] (8.66723,1.10793) -- (9.16723,1.10793) -- (9.16723,1.60793) -- (8.66723,1.60793) -- cycle;

        \endpgfonlayer
            
        \end{tikzpicture}   
    \end{center}
    \caption{The process described in the proof of Theorem~\ref{theorem:disjointcycleslocallyirregularcoloring}.
    From left to right: 
    (1) A triple and two pairs of vertices are highlighted in yellow;
    (2) The triple and the pairs are contracted into three vertices, 
    yielding a bipartite graph \(H\) with maximum degree $3$. 
    Red, blue, and green illustrate a proper edge coloring of \(H\);
    (3) The proper edge coloring of \(H\) is used to obtain a $3LI$-coloring of the original graph.}
    \label{reductionexample}
    \end{figure}
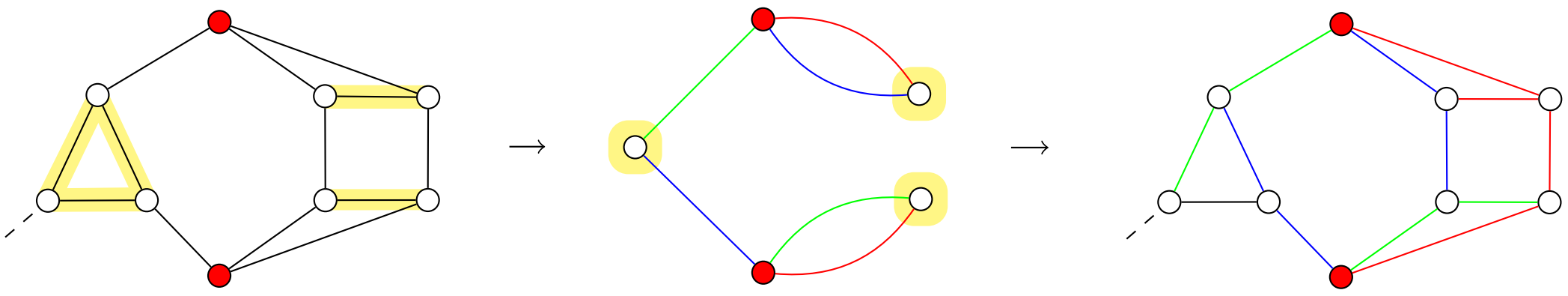

Now, we use $c$ to obtain a locally irregular coloring of $E(G)$. 
By construction, every path in $\mathcal{P}$ has precisely one edge already colored in $H$, 
and we color its remaining edge (that is on a cycle in $G'$) with the same color. 
Since each edge of $G'$ is in the same pair or triple of at least one of its neighbors in $G'$, 
each path $P$ of $\mathcal{P}$ is colored with the same color of at most one other path of $\mathcal{P}$ that shares a vertex with $P$.
In other words, let \(u_1, u_2, u_3, u_4,u_5\) be consecutive vertices of a cycle in \(G'\) for which \(\{u_1,u_2\}\) and \(\{u_3,u_4\}\) are pairs defined above.
For \(i \in [4]\) let \(c_i = c(u_i u^*_i)\).
Then the path \(P_{u_i} = u^*_i u_i u_{i+1}\) is colored with \(c_i\).
Since \(c\) is a proper edge coloring of \(H\),
we have \(c_1 \neq c_2\) and \(c_3 \neq c_4\),
but possibly \(c_2 = c_3\).
If \(c_2 \neq c_3\), then \(P_{u_2}\) and \(P_{u_3}\) are isolated copies of \(P_2\) in the graphs induced by colors \(c_2\) and \(c_3\) respectively,
while if \(c_2 = c_3\), then \(P_{u_2} \cup P_{u_3}\) is an 
isolated tree with four edges and a vertex of degree \(3\) in the graph induced by color \(c_2\).
Therefore, each color consists of vertex-disjoint paths of length $2$ and trees with four edges in which there is a vertex of degree $3$, all of which are locally irregular graphs.
\end{proof}

\section{Snarks}

By Vizing's Theorem, any graph $G$ can be properly edge-colored using at most $\Delta(G) +1$ colors. 
In particular, this implies that for cubic graphs, no more than four colors is needed.
In this section, we explore the irregular chromatic index of cubic bridgeless graphs that are not $3$-edge colorable, known as \emph{snarks}\footnote{In fact, there are competing definitions of snarks in the literature, which may consider girth and cyclic-edge-connectivity.}.

Snarks are particularly important in graph theory because they are minimum counterexamples for several conjectures 
such as 
Tutte’s 5-Flow Conjecture (see~\cite{zhang1997integer}), 
Berge--Fulkerson Conjecture (see~\cite{fulkerson1971blocking}), 
and the Cycle Double Cover Conjecture (see~\cite{jaeger1985survey}),
which was recently verified by OpenAI~\cite{openai2026}. 
In this section, we show that every flower snark, Goldberg snark, Loupekine snark and Blanusa snark has locally irregular chromatic index~2. 
Throughout this section, operations on indices are taken modulo~$k$;
edges colored with colors \(1\) and \(2\) are illustrated by, respectively,
red and blue lines;
and given a vertex \(u\) in a graph \(G\) whose edges are colored with colors \(1\) and \(2\),
we denote by \(d_1(u)\) and \(d_2(u)\) the number of edges of \(G\) incident to \(u\)
that are colored with colors \(1\) and \(2\), respectively.

\subsection{Flower snarks}\label{sec:flower-snarks}

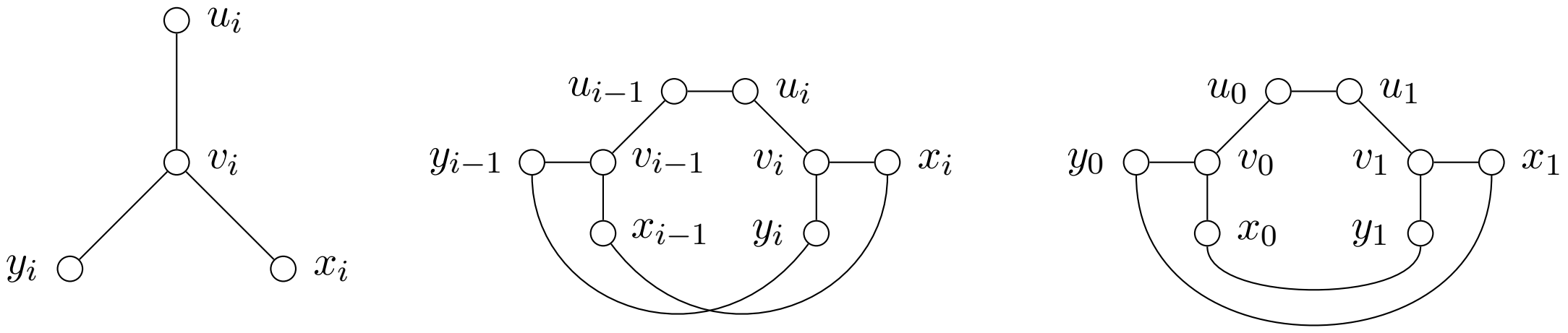
\begin{figure}[h]
		\begin{center}
			\begin{tikzpicture}
			[scale=0.65,auto=left]   
			\tikzstyle{every node}=[circle, draw, fill=none,
			inner sep=2.3pt, minimum width=2.3pt]
			
			\node[label=0:\small $u_i$]  (a) at (3,5) {}; 
			\node[label=right:\small $v_i$]  (b) at (3,3) {}; 
			\node[label=left:\small $y_i$]  (c) at (1.5,1.5) {}; 
			\node[label=right:\small $x_i$]  (d) at (4.5,1.5) {}; 
			
			
			\node[label=left:\small $y_{i-1}$]  (e) at (8,3) {}; 
			\node[label=0:\small $v_{i-1}$]  (f) at (9,3) {}; 
			\node[label=180:\small $u_{i-1}$]  (g) at (10,4) {}; 
			\node[label=0:\small $u_i$]  (h) at (11,4) {}; 
			\node[label=180:\small $v_i$]  (i) at (12,3) {}; 
			\node[label=right:\small $x_i$]  (j) at (13,3) {};
			\node[label=0:\small $x_{i-1}$]  (k) at (9,2) {}; 
			\node[label=180:\small $y_i$]  (l) at (12,2)  {};

			\draw (a) -- (b);
			\draw (b) -- (c);
			\draw (b) -- (d);
			\draw (e) -- (f);
			\draw (f) -- (k);
			\draw (f) -- (g);
			\draw (g) -- (h);
			\draw (h) -- (i);
			\draw (i) -- (j);
			\draw (i) -- (l);
			\draw  (e) .. controls (8,1)
			and (10.5,0) .. (l);
			\draw  (j) .. controls (13,1)
			and (10.5,0) .. (k);

			
			\node[label=left:\small $y_0$]  (ee) at (16.5,3) {}; 
			\node[label=0:\small $v_0$]  (ff) at (17.5,3) {}; 
			\node[label=180:\small $u_0$]  (gg) at (18.5,4) {}; 
			\node[label=0:\small $u_1$]  (hh) at (19.5,4) {}; 
			\node[label=180:\small $v_1$]  (ii) at (20.5,3) {}; 
			\node[label=right:\small $x_1$]  (jj) at (21.5,3) {};
			\node[label=0:\small $x_0$]  (kk) at (17.5,2) {}; 
			\node[label=180:\small $y_1$]  (ll) at (20.5,2)  {};

			\draw (ee) -- (ff);
			\draw (ff) -- (kk);
			\draw (ff) -- (gg);
			\draw (gg) -- (hh);
			\draw (hh) -- (ii);
			\draw (ii) -- (jj);
			\draw (ii) -- (ll);
			\draw  (ee) .. controls (16.5,0)
			and (21.5,0) .. (jj);
			\draw  (ll) .. controls (20.5,1)
			and (17.5,1) .. (kk);
			
			\end{tikzpicture}   
		\end{center}
		\caption{The block $B_i$ and the connection edges between two consecutive blocks $B_{i-1}$ and $B_i$, and $B_0$ and $B_1$.} 
		\label{fig:blocksandconnectionsflowersnark}
	\end{figure}

Let $k \geq 3$ be an odd positive integer. 
Given $i\in \{0,\ldots, k-1\}$, the \emph{block} $B_i$ is the graph with vertex set $V(B_i) = \{u_i, v_i, x_i, y_i\}$ and edge set $E(B_i) = \{u_iv_i, x_iv_i, y_iv_i\}$. 
The set of \emph{connecting edges} between two consecutive blocks $B_{i-1}$ and $B_i$ 
is the set $E_{i-1,i} = \{u_{i-1}u_i, x_{i-1}x_i, y_{i-1}
y_i\}$ (see Figure~\ref{fig:blocksandconnectionsflowersnark}).
The \emph{flower snark} of order $k$ (see~\cite{isaacs1975infinite}), denoted by~$F_k$, 
is a graph with $4k$ vertices obtained from the blocks $B_0,\ldots, B_{k-1}$ by adding the set of connecting edges $E_{i-1,i}$ for $i \in \{2,\ldots,k\}$ 
and the edges $E_{0,1} = \{u_0u_1,x_0y_1,y_0x_1\}$.

Note that the set \(I_k= \{v_0,\ldots, v_{k-1}\}\) is an independent set of \(F_k\)
for which \(F_k - I_k\) is a cycle,
and hence, by Theorem~\ref{theorem:disjointcycleslocallyirregularcoloring},
we have \(\chi'_{irr}(F_k) \leq 3\).
In what follows, we show that, in fact, we have \(\chi'_{irr}(F_k) = 2\).

\begin{theorem}\label{theorem:flowersnark2LI}
    If $G$ is a flower snark, then $\chi'_{irr}(G) = 2$.
\end{theorem}

\begin{figure}[H]
	\centering
	\begin{subfigure}[b]{0.48\textwidth}
		\centering
		\begin{tikzpicture}[scale=1, auto=left]
		\tikzstyle{every node}=[circle, draw, fill=none, inner sep=2pt, minimum width=2pt]
		\tikzstyle{lbl}=[draw=none, fill=none, font=\tiny, inner sep=1pt]

            \node[label=right:\tiny $u_3$]  (m) at (10.22221,3.39259) {};
            \node[label=right:\tiny $v_3$]  (n) at (10.22238,4.13275) {};
            \node[label=right:\tiny $x_3$]  (o) at (9.78883,4.82344) {};
            \node[label=right:\tiny $y_3$]  (p) at (10.6629,4.82168) {};
            \node[label=right:\tiny $u_2$]  (q) at (10.8553,2.94215) {};
            \node[label=right:\tiny $v_2$]  (r) at (11.56739,3.14304) {};
            \node[label=right:\tiny $x_2$]  (s) at (12.06287,3.80529) {};
            \node[label=right:\tiny $y_2$]  (t) at (12.34535,2.96156) {};
            \node[label=right:\tiny $u_1$]  (u) at (10.58461,2.18659) {};
            \node[label=right:\tiny $v_1$]  (v) at (11.00806,1.55964) {};
            \node[label=right:\tiny $y_1$]  (w) at (11.02698,0.81165) {};
            \node[label=right:\tiny $x_1$]  (z) at (11.74119,1.31776) {};
            \node[label=right:\tiny $u_0$]  (a1) at (9.83208,2.19884) {};
            \node[label=right:\tiny $v_0$]  (b1) at (9.39096,1.58536) {};
            \node[label=-45:\tiny $y_0$]  (c1) at (8.70111,1.34645) {};
            \node[label=below:\tiny $x_0$]  (d1) at (9.35225,0.81671) {};
            \node[label=right:\tiny $u_{4}$]  (e1) at (9.56692,2.92684) {};
            \node[label=right:\tiny $v_{4}$]  (f1) at (8.87427,3.11332) {};
            \node[label=right:\tiny $y_{4}$]  (g1) at (8.3774,3.78883) {};
            \node[label=right:\tiny $x_{4}$]  (h1) at (8.08226,2.94794) {};

            \draw[red] (v) -- (u);
            \draw[red] (v) -- (w);
            \draw[red] (v) -- (z);
            \draw[red] (b1) -- (c1);
            \draw[red] (b1) -- (d1);

            \draw[red] (q) to [bend left=20] (u);

            \draw[red] (d1) -- (w);
            \path[red] (c1) edge [out = 270, in = 270, distance = 16mm] (z);
            \path[red] (h1) edge [out = 210, in = 210, distance = 16mm] (d1);
            \path[red] (g1) edge [out = 185, in = 185, distance = 16mm] (c1);

		\end{tikzpicture}
		\caption{}
		\label{fig:component-c1}
	\end{subfigure}
	\hspace{-0.5cm}
	\begin{subfigure}[b]{0.48\textwidth}
		\centering
		\begin{tikzpicture}[scale=1, auto=left]
		\tikzstyle{every node}=[circle, draw, fill=none, inner sep=2pt, minimum width=2pt]
		\tikzstyle{lbl}=[draw=none, fill=none, font=\tiny, inner sep=1pt]

		\node[label=right:\tiny $u_3$]  (m) at (10.22221,3.39259) {};
            \node[label=right:\tiny $v_3$]  (n) at (10.22238,4.13275) {};
            \node[label=right:\tiny $x_3$]  (o) at (9.78883,4.82344) {};
            \node[label=right:\tiny $y_3$]  (p) at (10.6629,4.82168) {};
            \node[label=right:\tiny $u_2$]  (q) at (10.8553,2.94215) {};
            \node[label=right:\tiny $v_2$]  (r) at (11.56739,3.14304) {};
            \node[label=right:\tiny $x_2$]  (s) at (12.06287,3.80529) {};
            \node[label=right:\tiny $y_2$]  (t) at (12.34535,2.96156) {};
            \node[label=right:\tiny $u_1$]  (u) at (10.58461,2.18659) {};
            \node[label=right:\tiny $v_1$]  (v) at (11.00806,1.55964) {};
            \node[label=right:\tiny $y_1$]  (w) at (11.02698,0.81165) {};
            \node[label=right:\tiny $x_1$]  (z) at (11.74119,1.31776) {};
            \node[label=45:\tiny $u_0$]  (a1) at (9.83208,2.19884) {};
            \node[label=right:\tiny $v_0$]  (b1) at (9.39096,1.58536) {};
            \node[label=right:\tiny $y_0$]  (c1) at (8.70111,1.34645) {};
            \node[label=right:\tiny $x_0$]  (d1) at (9.35225,0.81671) {};
            \node[label=right:\tiny $u_{4}$]  (e1) at (9.56692,2.92684) {};
            \node[label=45:\tiny $v_{4}$]  (f1) at (8.87427,3.11332) {};
            \node[label=right:\tiny $y_{4}$]  (g1) at (8.3774,3.78883) {};
            \node[label=below:\tiny $x_{4}$]  (h1) at (8.08226,2.94794) {};

		\draw[blue, thick] (b1) -- (a1); 
		\draw[blue, thick] (u) to [bend left=20] (a1);
		\draw[blue, thick] (a1) to [bend left=20] (e1);
		\draw[blue, thick] (f1) -- (e1);
		\draw[blue, thick] (f1) -- (g1); 
		\draw[blue, thick] (f1) -- (h1);

		\path[blue, thick] (o) edge [out = 135, in = 135, distance = 16mm] (h1); 
		\path[blue, thick] (p) edge [out = 115, in = 115, distance = 16mm] (g1); 

		\end{tikzpicture}
		\caption{}
		\label{fig:component-ck-1}
	\end{subfigure}

	\caption{\subref{fig:component-c1} and~\subref{fig:component-ck-1} illustrate, respectively, the remaining components $C_1'$ in $H_1$ and $C_{k-1}'$ in $H_2$ of $F_5$.}
	\label{fig:remaining-components}
\end{figure}
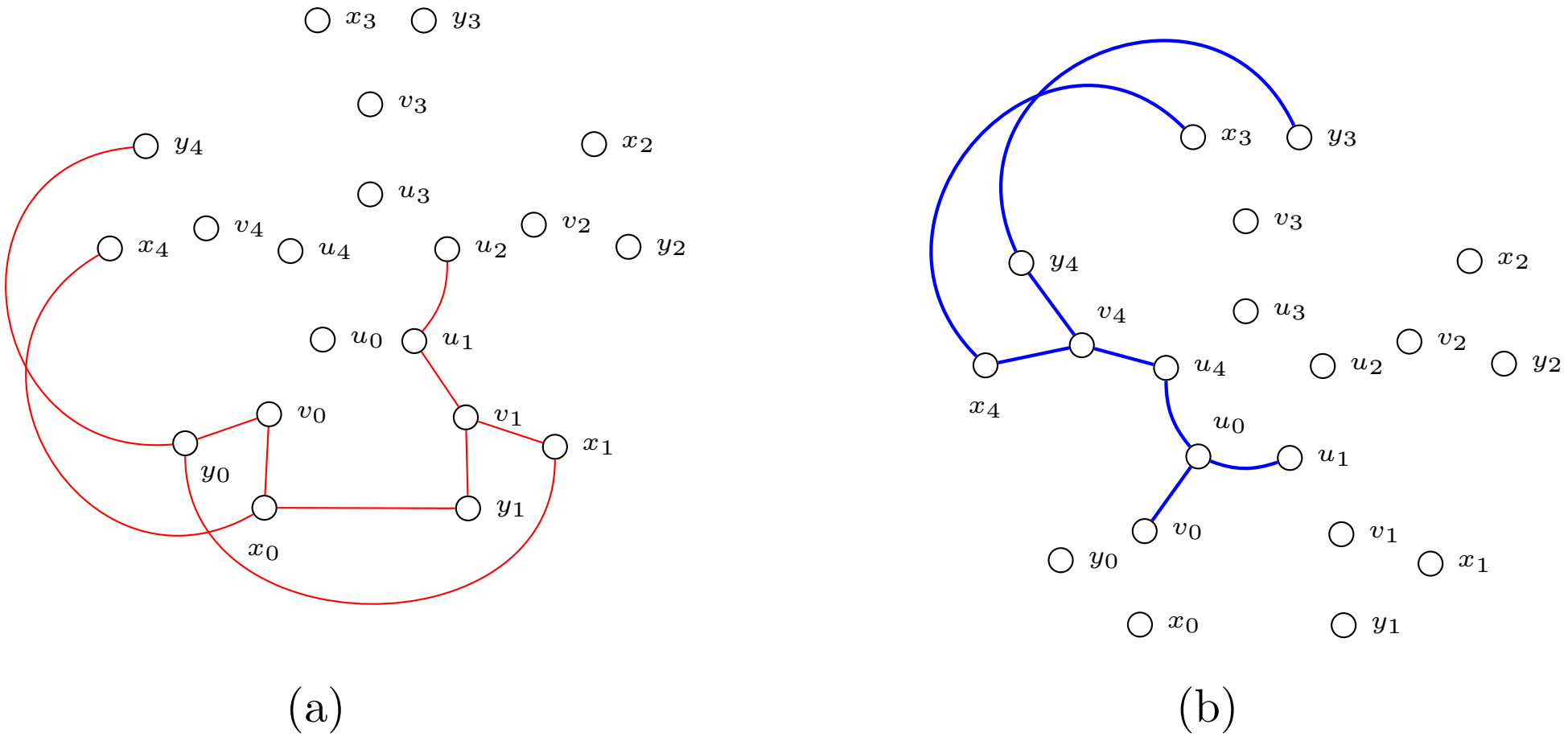

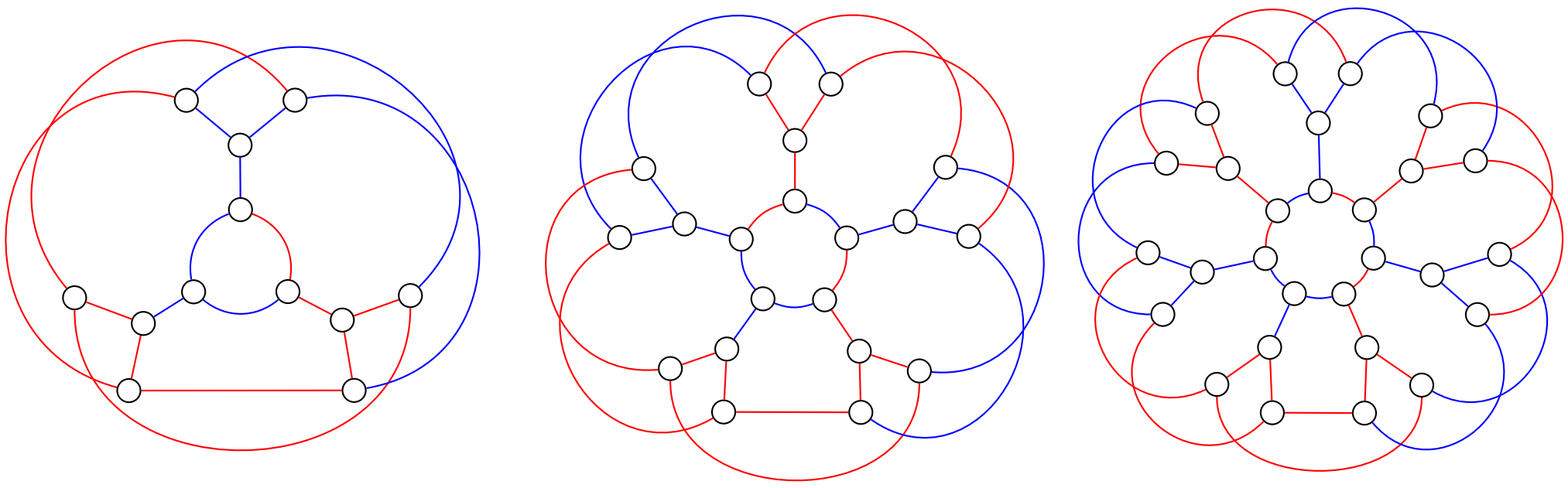
\begin{figure}[h]
  	\begin{center}
  		\begin{tikzpicture}
  		[scale=0.7,auto=left]   
  		\tikzstyle{every node}=[circle, draw, fill=none,
  		inner sep=2pt, minimum width=2pt]
  		
  		
  		    \node  (a) at (2.79243,4.62384) {};
            \node  (b) at (4.11933,4.62511) {};
            \node  (c) at (3.4484,4.0754) {};
            \node  (d) at (3.45364,3.28807) {};
            \node (e) at (2.88111,2.28433) {};
            \node  (f) at (2.26728,1.89792) {};
            \node  (g) at (1.42807,2.21141) {};
            \node (h) at (2.09079,1.07748) {};
            \node (i) at (4.03252,2.28705) {};
            \node (j) at (4.69605,1.93914) {};
            \node  (k) at (5.52743,2.2385) {};
            \node (l) at (4.84071,1.07986) {};

            
            \node (m) at (10.22221,3.39259) {};
            \node  (n) at (10.22238,4.13275) {};
            \node (o) at (9.78883,4.82344) {};
            \node (p) at (10.6629,4.82168) {};
            \node  (q) at (10.8553,2.94215) {};
            \node  (r) at (11.56739,3.14304) {};
            \node (s) at (12.06287,3.80529) {};
            \node  (t) at (12.34535,2.96156) {};
            \node  (u) at (10.58461,2.18659) {};
            \node  (v) at (11.00806,1.55964) {};
            \node  (w) at (11.02698,0.81165) {};
            \node  (z) at (11.74119,1.31776) {};
            \node  (a1) at (9.83208,2.19884) {};
            \node  (b1) at (9.39096,1.58536) {};
            \node  (c1) at (8.70111,1.34645) {};
            \node  (d1) at (9.35225,0.81671) {};
            \node (e1) at (9.56692,2.92684) {};
            \node (f1) at (8.87427,3.11332) {};
            \node  (g1) at (8.3774,3.78883) {};
            \node (h1) at (8.08226,2.94794) {};

            
            \node (i1) at (16.63584,3.51849) {};
            \node (j1) at (16.61268,4.34639) {};
            \node  (k1) at (16.20781,4.94749) {};
            \node  (l1) at (17.00308,4.94956) {};
            \node  (m1) at (17.17459,3.2848) {};
            \node (n1) at (17.74722,3.76086) {};
            \node  (o1) at (17.9826,4.43385) {};
            \node  (p1) at (18.53119,3.8849) {};
            \node (q1) at (17.28567,2.69553) {};
            \node (r1) at (18.00229,2.49024) {};
            \node (s1) at (18.55486,2.00592) {};
            \node (t1) at (18.82494,2.74186) {};
            \node (u1) at (16.92417,2.25674) {};
            \node (v1) at (17.20553,1.60413) {};
            \node (w1) at (17.17548,0.80287) {};
            \node (z1) at (17.87477,1.1446) {};
            \node (a2) at (16.3195,2.26269) {};
            \node (b2) at (16.01759,1.60638) {};
            \node (c2) at (15.37351,1.15338) {};
            \node (d2) at (16.05059,0.80756) {};
            \node (e2) at (15.96629,2.69159) {};
            \node (f2) at (15.19608,2.52533) {};
            \node (g2) at (14.53337,2.76101) {};
            \node (h2) at (14.7144,2.00824) {};
            \node (i2) at (16.11757,3.27417) {};
            \node (j2) at (15.51107,3.79141) {};
            \node (k2) at (15.25627,4.46399) {};
            \node (l2) at (14.75815,3.85569) {};

  		\foreach \from/\to in {}
            \draw (\from) -- (\to);

            \draw[blue] (c) -- (a);
            \draw[blue] (c) -- (b);
            \draw[blue] (c) -- (d);
            \draw[blue] (f) -- (e);
            \draw[red] (f) -- (g);
            \draw[red] (f) -- (h);
            \draw[red] (j) -- (i);
            \draw[red] (j) -- (k);
            \draw[red] (j) -- (l);

            \draw[red] (d) to [bend left=40] (i);
            \draw[blue] (i) to [bend left=40] (e);
            \draw[blue] (e) to [bend left=40] (d);

            \path[red] (b) edge [out = 130, in = 130, distance = 23mm] (g);
            \path[red] (a) edge [out = 165, in = 165, distance = 23mm] (h);
            \path[red] (g) edge [out = 270, in = 270, distance = 23mm] (k);
            \draw[red]  (h) -- (l);
            \path[blue] (a) edge [out = 45, in = 45, distance = 23mm] (k);
            \path[blue] (b) edge [out = 10, in = 10, distance = 23mm] (l);

            \draw[red] (n) -- (o);
            \draw[red] (n) -- (p);
            \draw[red] (n) -- (m);
            \draw[blue] (f1) -- (e1);
            \draw[blue] (f1) -- (g1);
            \draw[blue] (f1) -- (h1);
            \draw[blue] (r) -- (q);
            \draw[blue] (r) -- (s);
            \draw[blue] (r) -- (t);
            \draw[red] (v) -- (u);
            \draw[red] (v) -- (w);
            \draw[red] (v) -- (z);
            \draw[blue] (b1) -- (a1);
            \draw[red] (b1) -- (c1);
            \draw[red] (b1) -- (d1);

            \draw[blue] (m) to [bend left=20] (q);
            \draw[red] (q) to [bend left=20] (u);
            \draw[blue] (u) to [bend left=20] (a1);
            \draw[blue] (a1) to [bend left=20] (e1);
            \draw[red] (e1) to [bend left=20] (m);

            \path[blue] (o) edge [out = 135, in = 135, distance = 16mm] (h1);
            \path[blue] (p) edge [out = 115, in = 115, distance = 16mm] (g1);
            \draw[red] (d1) -- (w);
            \path[red] (c1) edge [out = 270, in = 270, distance = 16mm] (z);
            \path[red] (h1) edge [out = 210, in = 210, distance = 16mm] (d1);
            \path[red] (g1) edge [out = 185, in = 185, distance = 16mm] (c1);
            \path[blue] (w) edge [out = 325, in = 325, distance = 16mm] (t);
            \path[blue] (z) edge [out = 355, in = 355, distance = 16mm] (s);
            \path[red] (t) edge [out = 400, in = 400, distance = 16mm] (p);
            \path[red] (s) edge [out = 425, in = 425, distance = 16mm] (o);

            \draw[blue] (j1) -- (k1);
            \draw[blue] (j1) -- (l1);
            \draw[blue] (j1) -- (i1);
            \draw[red] (n1) -- (o1);
            \draw[red] (n1) -- (p1);
            \draw[red] (n1) -- (m1);
            \draw[blue] (r1) -- (t1);
            \draw[blue] (r1) -- (s1);
            \draw[blue] (r1) -- (q1);
            \draw[red] (v1) -- (u1);
            \draw[red] (v1) -- (z1);
            \draw[red] (v1) -- (w1);
            \draw[blue] (b2) -- (a2);
            \draw[red] (b2) -- (c2);
            \draw[red] (b2) -- (d2);
            \draw[blue] (f2) -- (e2);
            \draw[blue] (f2) -- (g2);
            \draw[blue] (f2) -- (h2);
            \draw[red] (j2) -- (k2);
            \draw[red] (j2) -- (l2);
            \draw[red] (j2) -- (i2);

            \draw[red] (i1) to [bend left=13] (m1);
            \draw[blue] (m1) to [bend left=13] (q1);
            \draw[red] (q1) to [bend left=13] (u1);
            \draw[blue] (u1) to [bend left=13] (a2);
            \draw[blue] (a2) to [bend left=13] (e2);
            \draw[red] (e2) to [bend left=13] (i2);
            \draw[blue] (i2) to [bend left=13] (i1);

            \draw[red] (d2) -- (w1);
            \path[red] (c2) edge [out = 270, in = 270, distance = 12mm] (z1);
            \path[red] (l1) edge [out = 110, in = 110, distance = 12mm] (k2);
            \path[red] (k1) edge [out = 130, in = 130, distance = 12mm] (l2);
            \path[blue] (k2) edge [out = 155, in = 155, distance = 12mm] (g2);
            \path[blue] (l2) edge [out = 180, in = 180, distance = 12mm] (h2);
            \path[red] (g2) edge [out = 205, in = 205, distance = 12mm] (c2);
            \path[red] (h2) edge [out = 225, in = 225, distance = 12mm] (d2);
            \path[blue] (w1) edge [out = 310, in = 310, distance = 12mm] (s1);
            \path[blue] (z1) edge [out = 330, in = 330, distance = 12mm] (t1);
            \path[red] (s1) edge [out = 360, in = 360, distance = 12mm] (p1);
            \path[red] (t1) edge [out = 385, in = 385, distance = 12mm] (o1);
            \path[blue] (p1) edge [out = 415, in = 415, distance = 12mm] (l1);
            \path[blue] (o1) edge [out = 435, in = 435, distance = 12mm] (k1);

  		\end{tikzpicture}   
  	\end{center}
   \caption{A $2LI$-coloring of the snarks $F_3$, $F_5$ and $F_7$.}
   \label{fig:2licoloracaof357}
  \end{figure}

\begin{proof}
    Let \(G\) be a flower snark of order \(k\)
    with blocks \(B_0, \ldots, B_{k-1}\) as above.
    We color $G$ as follows. 
    Let $C_i = E(B_i) \cup \{u_iu_{i+1}\} \cup (E_{i-1,i}\setminus\{u_{i-1}u_i\})$ for $i \in \{0,\ldots, k-1\}$. 
    Observe that \(E(G)\) is the disjoint union of \(C_0,\ldots, C_{k-1}\).
    For \(i \neq 0\), we color the edges in $C_i$ with color~$1$ if~$i$ is odd, 
    and with color~$2$ if~$i$ is even.
    It remains to color the edges of \(C_0\).
    The edges in $\{y_0v_0,x_0v_0\} \cup (E_{k-1,0}\setminus\{u_{k-1}u_0\})$ are colored with color $1$ while the edges $v_0u_0, u_0u_1$ are colored with color $2$
    (see Figure~\ref{fig:2licoloracaof357}). 

    Let \(H_1\) and \(H_2\) be the graphs induced by the edges colored \(1\) and \(2\),
    respectively.
    Note that \(C_i\) induces a component of \(H_1\) whenever \(i\) is odd and \(i \neq 1\);
    and \(C_i\) induces a component of \(H_2\) whenever \(i\) is even and \(i \notin \{0, k-1\}\).
    The remaining component \(C_1'\) of \(H_1\) is obtained from \(C_1\) by adding the edges \(y_0v_0, x_0v_0\) and \(E_{k-1,0}\setminus\{u_{k-1}u_0\}\);
    and the remaining component \(C_{k-1}'\) of \(H_2\) is obtained from
    \(C_{k-1}\) by adding the edges \(v_0u_0, u_0u_1\) (see Figures~\ref{fig:remaining-components}\subref{fig:component-c1} and~\ref{fig:remaining-components}\subref{fig:component-ck-1}, respectively).
    Since \(C_i\) induces a graph obtained from \(K_{1,3}\) by subdividing each of its edges precisely once, \(C_i\) is a locally irregular graph for every \(i\).
    Moreover, note that in \(C_{k-1}\), the vertex \(u_0\) has degree \(1\),
    and its only neighbor, namely \(u_{k-1}\), has degree \(2\),
    while in \(C_{k-1}'\), the vertex \(u_0\) has degree \(3\),
    and its neighbors have degree either \(1\) or \(2\).
    Therefore, \(C_{k-1}'\) is a locally irregular graph.
    Similarly to the case of \(C_{k-1}'\),
    note that in \(C_1\), the vertices \(x_0\) and \(y_0\) have degree \(1\),
    and their neighbors, namely \(y_1\) and \(x_1\), respectively, have degree \(2\),
    while in \(C_1'\), the vertices \(x_0\) and \(y_0\) have degree \(3\),
    and their neighbors, namely \(x_{k-1}\), \(y_{k-1}\), \(v_0\), \(x_1\), and \(y_1\),
    have degree either \(1\) or \(2\).
    Therefore, \(C_1'\) is a locally irregular graph.
    This concludes the proof.
\end{proof}

\subsection{Goldberg snarks}\label{sec:goldberg-snarks}

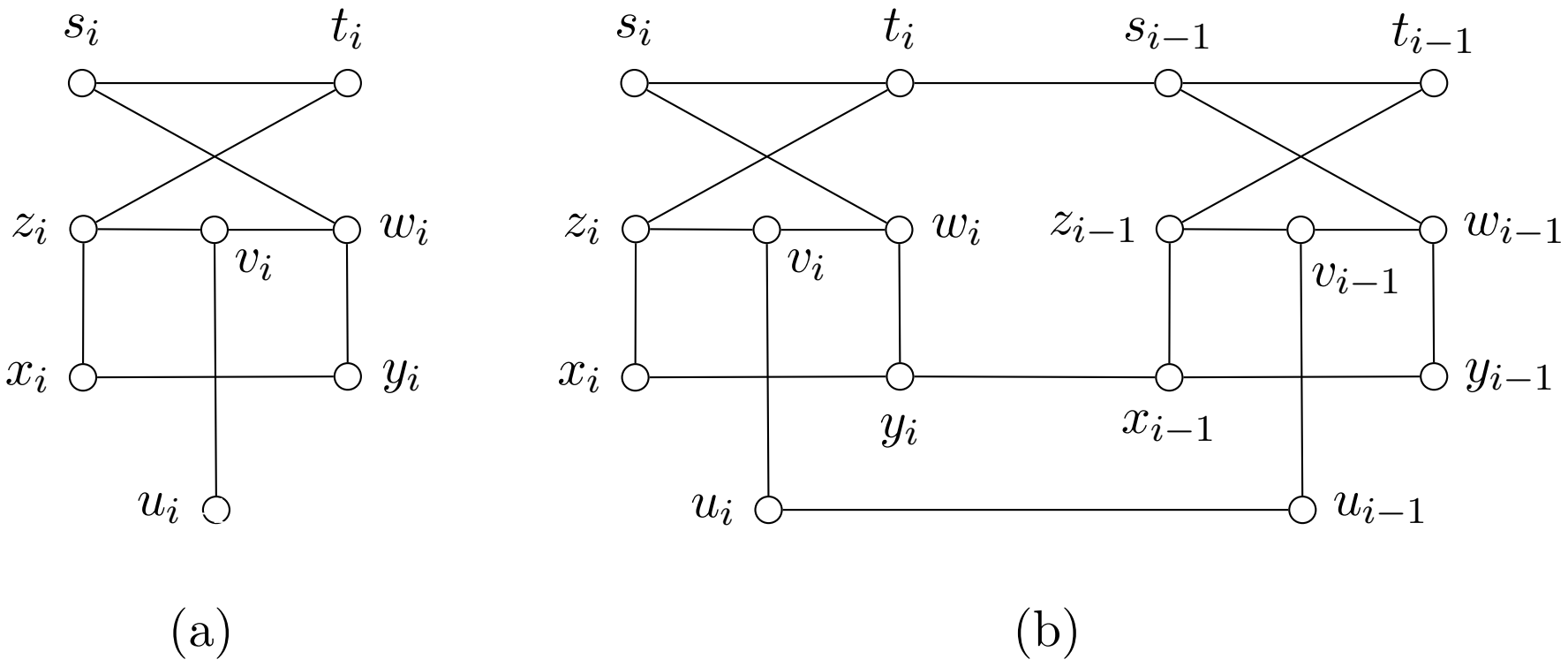
\begin{figure}[htbp]
 	\centering
 	\makebox[\textwidth][c]{
 	\begin{subfigure}[b]{3.2cm}
 		\centering
 		\begin{tikzpicture}[scale=2, auto=left]
 		\tikzstyle{every node}=[circle, draw, fill=none, inner sep=2pt, minimum width=2pt]

 		\node[label=above:\small $s_{i}$]  (a) at (-0.61271,2.99824) {};
 		\node[label=above:\small $t_i$]  (b) at (0.38221,2.99824) {};
 		\node[label=left:\small $z_i$]   (c) at (-0.6076,2.45196) {};
 		\node[label=330:\small $v_i$]    (d) at (-0.11691,2.4492) {};
 		\node[label=right:\small $w_i$]  (e) at (0.37888,2.4492) {};
 		\node[label=left:\small $x_i$]   (f) at (-0.60938,1.89684) {};
 		\node[label=right:\small $y_i$]  (g) at (0.38221,1.90017) {};
 		\node[label={[label distance=-10pt]left:\small $u_{i{\color{white}-1}}$}]   (h) at (-0.11026,1.40104) {};

 		\draw (a) -- (b);
 		\draw (a) -- (e);
 		\draw (b) -- (c);
 		\draw (c) -- (d);
 		\draw (c) -- (f);
 		\draw (d) -- (e);
 		\draw (d) -- (h);
 		\draw (e) -- (g);
 		\draw (f) -- (g);
 		\end{tikzpicture}
 		\caption{}
 		\label{fig:blockbkgoldberg}
 	\end{subfigure}
 	\hspace{0.8cm}
 	\begin{subfigure}[b]{7.6cm}
 		\centering
 		\begin{tikzpicture}[scale=2, auto=left]
 		\tikzstyle{every node}=[circle, draw, fill=none, inner sep=2pt, minimum width=2pt]
 		\node[label=above:\small $s_{i}$]   (i) at (-0.01271,2.99824) {};
 		\node[label=above:\small $t_{i}$]   (j) at (0.98221,2.99824) {};
 		\node[label=left:\small $z_{i}$]    (k) at (-0.0076,2.45196) {};
 		\node[label=330:\small $v_{i}$]     (l) at (0.48309,2.4492) {};
 		\node[label=right:\small $w_{i}$]   (m) at (0.97888,2.4492) {};
 		\node[label=left:\small $x_{i}$]    (n) at (-0.00938,1.89684) {};
 		\node[label=below:\small $y_{i}$]   (o) at (0.98221,1.90017) {};
 		\node[label=left:\small $u_{i}$]    (p) at (0.48974,1.40104) {};

 		\node[label={[label distance=-6pt]above:\small $s_{i-1}$}] (q) at (1.98729,2.99824) {};
 		\node[label={[label distance=-6pt]above:\small $t_{i-1}$}] (r) at (2.98221,2.99824) {};
 		\node[label=left:\small $z_{i-1}$]  (s) at (1.9924,2.45196) {};
 		\node[label=330:\small $v_{i-1}$]   (t) at (2.48309,2.4492) {};
 		\node[label=right:\small $w_{i-1}$] (u) at (2.97888,2.4492) {};
 		\node[label={[label distance=-6pt]below:\small $x_{i-1}$}] (v) at (1.99062,1.89684) {};
 		\node[label=right:\small $y_{i-1}$] (w) at (2.98221,1.90017) {};
 		\node[label=right:\small $u_{i-1}$] (z) at (2.48974,1.40104) {};

 		\draw (i) -- (j);
 		\draw (i) -- (m);
 		\draw (j) -- (q);
 		\draw (j) -- (k);
 		\draw (k) -- (l);
 		\draw (k) -- (n);
 		\draw (l) -- (m);
 		\draw (l) -- (p);
 		\draw (m) -- (o);
 		\draw (n) -- (o);
 		\draw (o) -- (v);
 		\draw (p) -- (z);
 		\draw (q) -- (r);
 		\draw (q) -- (u);
 		\draw (r) -- (s);
 		\draw (s) -- (t);
 		\draw (s) -- (v);
 		\draw (t) -- (u);
 		\draw (t) -- (z);
 		\draw (u) -- (w);
 		\draw (v) -- (w);
 		\end{tikzpicture}
 		\caption{}
 		\label{fig:connectionblockbkgoldberg}
 	\end{subfigure}

 	}

 	\caption{\subref{fig:blockbkgoldberg} and~\subref{fig:connectionblockbkgoldberg} illustrate, respectively, the block $B_i$ and the connection between two consecutive blocks $B_{i-1}$ and $B_i$.}
 	\label{blocobkeconexao}
 \end{figure}

Analogously to the Flower snarks (see Section~\ref{sec:flower-snarks}),
the Goldberg snarks are defined by means of blocks 
as follows.
Let $k\geq 3$ be an odd positive integer.
Given $i\in \{0,\ldots, k-1\}$, 
the \emph{block} $B_i$ is the graph with vertex set 
$V(B_i) = \{u_i,v_i,x_i,y_i,z_i,w_i,s_i,t_i\}$ 
and edge set 
$E(B_i)=\{u_iv_i, x_iy_i, x_iz_i,y_iw_i, z_iv_i, z_it_i, v_iw_i, w_is_i, s_it_i\}$ (see Figure~\ref{blocobkeconexao}\subref{fig:blockbkgoldberg}),
and the set of \emph{connecting edges} between two consecutive blocks $B_{i-1}$ and $B_i$ is defined as $E_{i-1,i}=\{s_{i-1}t_i, x_{i-1}y_i, u_{i-1}u_i\}$~(see Figure~\ref{blocobkeconexao}\subref{fig:connectionblockbkgoldberg}).
 The \emph{Goldberg snark} of order $k$ (see~\cite{isaacs1975infinite}), denoted by $G_k$, is a graph with $8k$ vertices
 obtained from the blocks $B_0, \ldots B_{k-1}$ by adding the set of connecting edges $E_{i-1,i}$ for $i \in \{1,\ldots,k\}$.
 Differently of the Flower snarks, in the Goldberg snarks, all the connecting edges set follow the same pattern.

\begin{theorem}\label{theorem:goldbergsnark2LI}
    If $G$ is a Goldberg snark, then $\chi'_{irr}(G) = 2$.
\end{theorem}

\begin{proof}
    Let \(G\) be a Goldberg snark of order \(k\)
    with blocks \(B_0, \ldots, B_{k-1}\) as above.
    We color $G$ as follows. 
    Let $C$ be the cycle $(y_0,x_0,\ldots,y_{k-1},x_{k-1},y_0)$.
    The edges of \(C\) are colored with color \(1\).
    For \(i\in\{0,\ldots, k-1\}\),
    the edge \(y_iw_i\) is colored with color \(1\),
    while the edge \(x_iz_i\) is colored with color \(2\).
    Since $C$ is an even cycle the vertices of $C$ satisfy the locally irregular condition. 

    Now, consider the edge set $S_i = \{v_iu_i, v_iz_i, v_iw_i, u_iu_{i+1}\}$. 
    For $S_i$ with $i\in \{1,\ldots,k-1\}$, if $i$ is odd, we color the edges of $S_i$ with color $2$,
    and if $i$ is even, we color with color $1$. 
    We color the edges $v_0u_0$ and $u_0u_1$ with color $1$,
    and the edges $v_0w_0$ and $v_0z_0$ with color~$2$
    (see Figure~\ref{fig:goldberg_color12}).
    Note that $d_1(u_0) = 3$, while $d_1(q) < 3$ for every \(q\in N(u_0)\), 
    and hence \(u_0\) satisfies the locally irregular condition. 
    Moreover, if \(i\) is odd, then we have \(d_2(u_i) = 2\) \(d_2(u_{i+1}) = 1\), \(d_2(v_i) = 3\),
    and if \(i\) is even and \(i\neq k-1\), then \(d_1(u_i) = 2\) \(d_1(u_{i+1}) = 1\), \(d_1(v_i) = 3\),
    and if \(i = k-1\), then \(d_1(u_i) = 2\) \(d_1(u_{i+1}) = 3\), \(d_1(v_i) = 3\).
    Therefore \(u_i\) satisfies the locally irregular condition for every \(i\). 

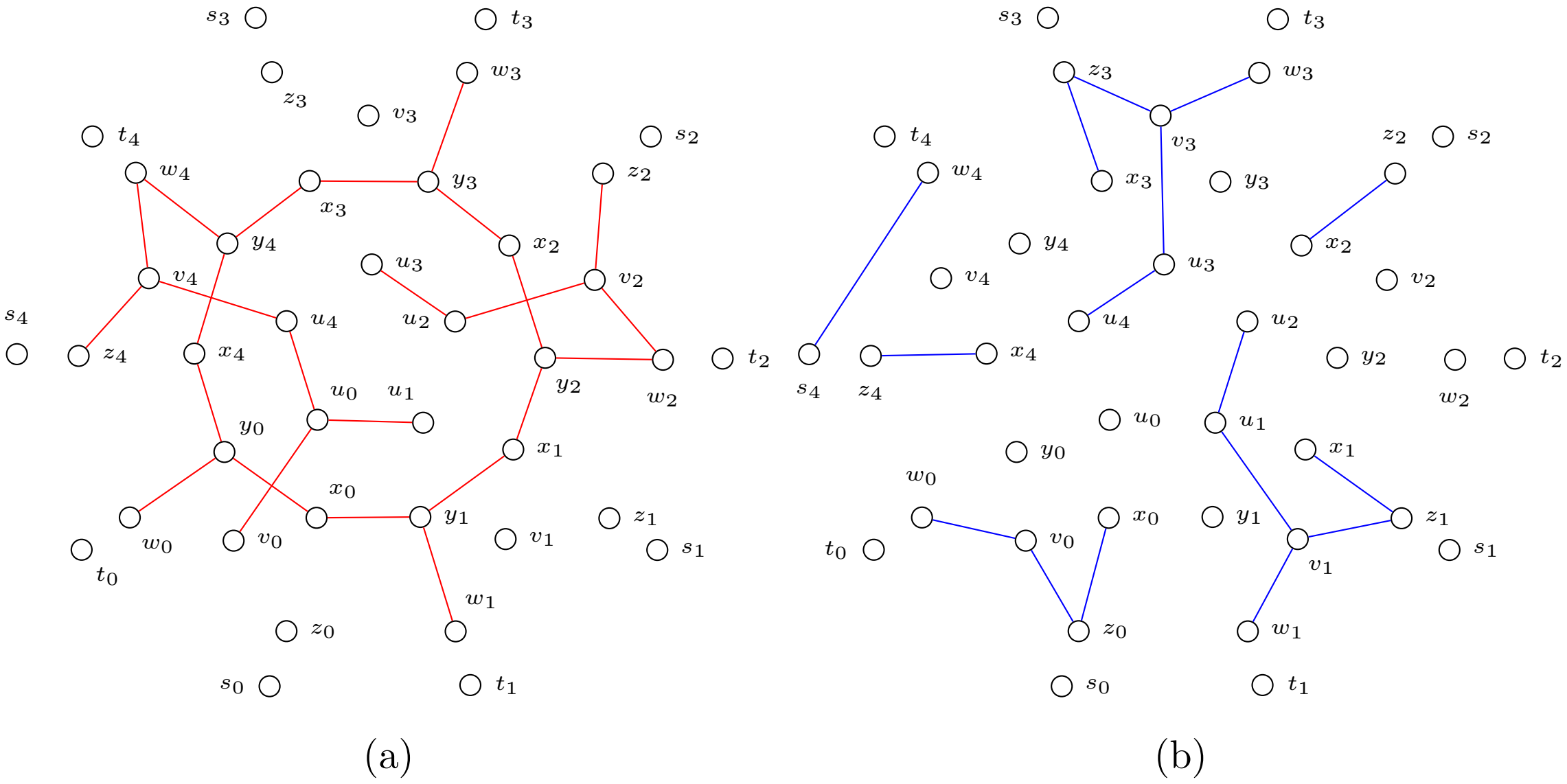
\begin{figure}
	\centering
	\begin{subfigure}[b]{0.48\textwidth}
		\centering
		\begin{tikzpicture}[scale=1, auto=left]
		\tikzstyle{every node}=[circle, draw, fill=none, inner sep=2pt, minimum width=2pt]
		\tikzstyle{lbl}=[draw=none, fill=none, font=\tiny, inner sep=1pt]

            \node[label=45:\tiny $u_0$] (a1) at (12.54609,3.05327) {}; 
            \node[label=right:\tiny $v_0$] (b1) at (11.73789,1.88872) {};
            \node[label=30:\tiny $y_0$] (c1) at (11.64923,2.74353) {}; 
            \node[label=45:\tiny $x_0$] (d1) at (12.53691,2.10908) {};
            \node[label=-45:\tiny $w_0$] (e1) at (10.73813,2.11219) {}; 
            \node[label=right:\tiny $z_0$] (f1) at (12.24696,1.01743) {};
            \node[label=-45:\tiny $t_0$] (g1) at (10.27403,1.80144) {}; 
            \node[label=left:\tiny $s_0$] (h1) at (12.08442,0.48662) {};

            \node[label=100:\tiny $u_1$] (i1) at (13.56354,3.02508) {}; 
            \node[label=right:\tiny $v_1$] (j1) at (14.35756,1.90444) {};
            \node[label=right:\tiny $y_1$] (k1) at (13.53648,2.11738) {}; 
            \node[label=right:\tiny $x_1$] (l1) at (14.43154,2.76702) {};
            \node[label=60:\tiny $w_1$] (m1) at (13.87663,1.01541) {}; 
            \node[label=right:\tiny $z_1$] (n1) at (15.35729,2.10474) {};
            \node[label=right:\tiny $t_1$] (o1) at (14.01806,0.49781) {}; 
            \node[label=right:\tiny $s_1$] (p1) at (15.8189,1.7995) {};

            \node[label=left:\tiny $u_2$] (q1) at (13.87221,4.00028) {}; 
            \node[label=right:\tiny $v_2$] (r1) at (15.21611,4.4006) {};
            \node[label=300:\tiny $y_2$] (s1) at (14.73906,3.65042) {}; 
            \node[label=right:\tiny $x_2$] (t1) at (14.39369,4.732) {};
            \node[label=below:\tiny $w_2$] (u1) at (15.87351,3.63173) {}; 
            \node[label=right:\tiny $z_2$] (v1) at (15.29597,5.42554) {};
            \node[label=right:\tiny $t_2$] (w1) at (16.44828,3.64309) {}; 
            \node[label=right:\tiny $s_2$] (z1) at (15.75647,5.78177) {};

            \node[label=right:\tiny $u_3$] (a2) at (13.06922,4.54981) {}; 
            \node[label=right:\tiny $v_3$] (b2) at (13.03645,5.98317) {};
            \node[label=right:\tiny $y_3$] (c2) at (13.61255,5.34656) {}; 
            \node[label=300:\tiny $x_3$] (d2) at (12.47045,5.35353) {};
            \node[label=right:\tiny $w_3$] (e2) at (13.98679,6.3955) {}; 
            \node[label=300:\tiny $z_3$] (f2) at (12.10684,6.40153) {};
            \node[label=right:\tiny $t_3$] (g2) at (14.16618,6.91193) {}; 
            \node[label=left:\tiny $s_3$] (h2) at (11.95089,6.92611) {};

            \node[label=right:\tiny $u_4$] (i2) at (12.24844,4.00323) {}; 
            \node[label=right:\tiny $v_4$] (j2) at (10.92181,4.41724) {};
            \node[label=right:\tiny $y_4$] (k2) at (11.67857,4.75168) {}; 
            \node[label=right:\tiny $x_4$] (l2) at (11.36006,3.69074) {};
            \node[label=right:\tiny $w_4$] (m2) at (10.79614,5.43265) {}; 
            \node[label=right:\tiny $z_4$] (n2) at (10.24505,3.66862) {};
            \node[label=right:\tiny $t_4$] (o2) at (10.37845,5.78297) {}; 
            \node[label=90:\tiny $s_4$] (p2) at (9.65088,3.68558) {};
  		
  		\foreach \from/\to in {} 
            \draw (\from) -- (\to);
  		
  		    \draw[red] (a1) -- (b1);
            \draw[red] (c1) -- (d1);
            \draw[red] (e1) -- (c1);
            
            \draw[red] (k1) -- (l1);
            \draw[red] (k1) -- (m1);
            
            \draw[red] (q1) -- (r1);
            \draw[red] (t1) -- (s1);
            \draw[red] (s1) -- (u1);
            \draw[red] (r1) -- (v1);
            \draw[red] (r1) -- (u1);

            \draw[red] (c2) -- (d2);
            \draw[red] (c2) -- (e2);

            \draw[red] (i2) -- (j2);
            \draw[red] (j2) -- (m2);
            \draw[red] (j2) -- (n2);
            \draw[red] (m2) -- (k2);
            \draw[red] (k2) -- (l2);

            \draw[red] (d2) -- (k2);
            \draw[red] (l2) -- (c1);
            \draw[red] (d1) -- (k1);
            \draw[red] (l1) -- (s1);
            \draw[red] (t1) -- (c2);

            \draw[red] (a2) -- (q1);
            \draw[red] (i2) -- (a1);
            \draw[red] (a1) -- (i1);


		\end{tikzpicture}
		\caption{}
		\label{fig:goldberg-color1}
	\end{subfigure}
	\hspace{-0.2cm}
	\begin{subfigure}[b]{0.48\textwidth}
		\centering
		\begin{tikzpicture}[scale=1, auto=left]
		\tikzstyle{every node}=[circle, draw, fill=none, inner sep=2pt, minimum width=2pt]
		\tikzstyle{lbl}=[draw=none, fill=none, font=\tiny, inner sep=1pt]

            \node[label=right:\tiny $u_0$] (a1) at (12.54609,3.05327) {}; 
            \node[label=right:\tiny $v_0$] (b1) at (11.73789,1.88872) {};
            \node[label=right:\tiny $y_0$] (c1) at (11.64923,2.74353) {}; 
            \node[label=right:\tiny $x_0$] (d1) at (12.53691,2.10908) {};
            \node[label=above:\tiny $w_0$] (e1) at (10.73813,2.11219) {}; 
            \node[label=right:\tiny $z_0$] (f1) at (12.24696,1.01743) {};
            \node[label=left:\tiny $t_0$] (g1) at (10.27403,1.80144) {}; 
            \node[label=right:\tiny $s_0$] (h1) at (12.08442,0.48662) {};

            \node[label=right:\tiny $u_1$] (i1) at (13.56354,3.02508) {}; 
            \node[label=300:\tiny $v_1$] (j1) at (14.35756,1.90444) {};
            \node[label=right:\tiny $y_1$] (k1) at (13.53648,2.11738) {}; 
            \node[label=right:\tiny $x_1$] (l1) at (14.43154,2.76702) {};
            \node[label=right:\tiny $w_1$] (m1) at (13.87663,1.01541) {}; 
            \node[label=right:\tiny $z_1$] (n1) at (15.35729,2.10474) {};
            \node[label=right:\tiny $t_1$] (o1) at (14.01806,0.49781) {}; 
            \node[label=right:\tiny $s_1$] (p1) at (15.8189,1.7995) {};
            \node[label=right:\tiny $u_2$] (q1) at (13.87221,4.00028) {};
            \node[label=right:\tiny $v_2$] (r1) at (15.21611,4.4006) {};
            \node[label=right:\tiny $y_2$] (s1) at (14.73906,3.65042) {}; 
            \node[label=right:\tiny $x_2$] (t1) at (14.39369,4.732) {};
            \node[label=below:\tiny $w_2$] (u1) at (15.87351,3.63173) {}; 
            \node[label=above:\tiny $z_2$] (v1) at (15.29597,5.42554) {};
            \node[label=right:\tiny $t_2$] (w1) at (16.44828,3.64309) {}; 
            \node[label=right:\tiny $s_2$] (z1) at (15.75647,5.78177) {};

            \node[label=right:\tiny $u_3$] (a2) at (13.06922,4.54981) {}; 
            \node[label=300:\tiny $v_3$] (b2) at (13.03645,5.98317) {};
            \node[label=right:\tiny $y_3$] (c2) at (13.61255,5.34656) {}; 
            \node[label=right:\tiny $x_3$] (d2) at (12.47045,5.35353) {};
            \node[label=right:\tiny $w_3$] (e2) at (13.98679,6.3955) {}; 
            \node[label=right:\tiny $z_3$] (f2) at (12.10684,6.40153) {};
            \node[label=right:\tiny $t_3$] (g2) at (14.16618,6.91193) {}; 
            \node[label=left:\tiny $s_3$] (h2) at (11.95089,6.92611) {};

            \node[label=right:\tiny $u_4$] (i2) at (12.24844,4.00323) {}; 
            \node[label=right:\tiny $v_4$] (j2) at (10.92181,4.41724) {};
            \node[label=right:\tiny $y_4$] (k2) at (11.67857,4.75168) {}; 
            \node[label=right:\tiny $x_4$] (l2) at (11.36006,3.69074) {};
            \node[label=right:\tiny $w_4$] (m2) at (10.79614,5.43265) {}; 
            \node[label=below:\tiny $z_4$] (n2) at (10.24505,3.66862) {};
            \node[label=right:\tiny $t_4$] (o2) at (10.37845,5.78297) {}; 
            \node[label=below:\tiny $s_4$] (p2) at (9.65088,3.68558) {};
  		
  		\foreach \from/\to in {} 
            \draw (\from) -- (\to);
  		
            \draw[blue] (b1) -- (e1);
            \draw[blue] (b1) -- (f1);
            \draw[blue] (f1) -- (d1);

            \draw[blue] (i1) -- (j1);
            \draw[blue] (l1) -- (n1);
            \draw[blue] (j1) -- (n1);
            \draw[blue] (j1) -- (m1);

            \draw[blue] (t1) -- (v1);

            \draw[blue] (a2) -- (b2);
            \draw[blue] (d2) -- (f2);
            \draw[blue] (b2) -- (e2);
            \draw[blue] (b2) -- (f2);

            \draw[blue] (n2) -- (l2);
            \draw[blue] (m2) -- (p2);

            \draw[blue] (a2) -- (i2);
            \draw[blue] (i1) -- (q1);

		\end{tikzpicture}
		\caption{}
		\label{fig:goldberg-color2}
	\end{subfigure}

	\caption{\subref{fig:goldberg-color1} and~\subref{fig:goldberg-color2} illustrate, respectively, the partial coloring of $G_5$ with color $1$ and~$2$.}
	\label{fig:goldberg_color12}
\end{figure}

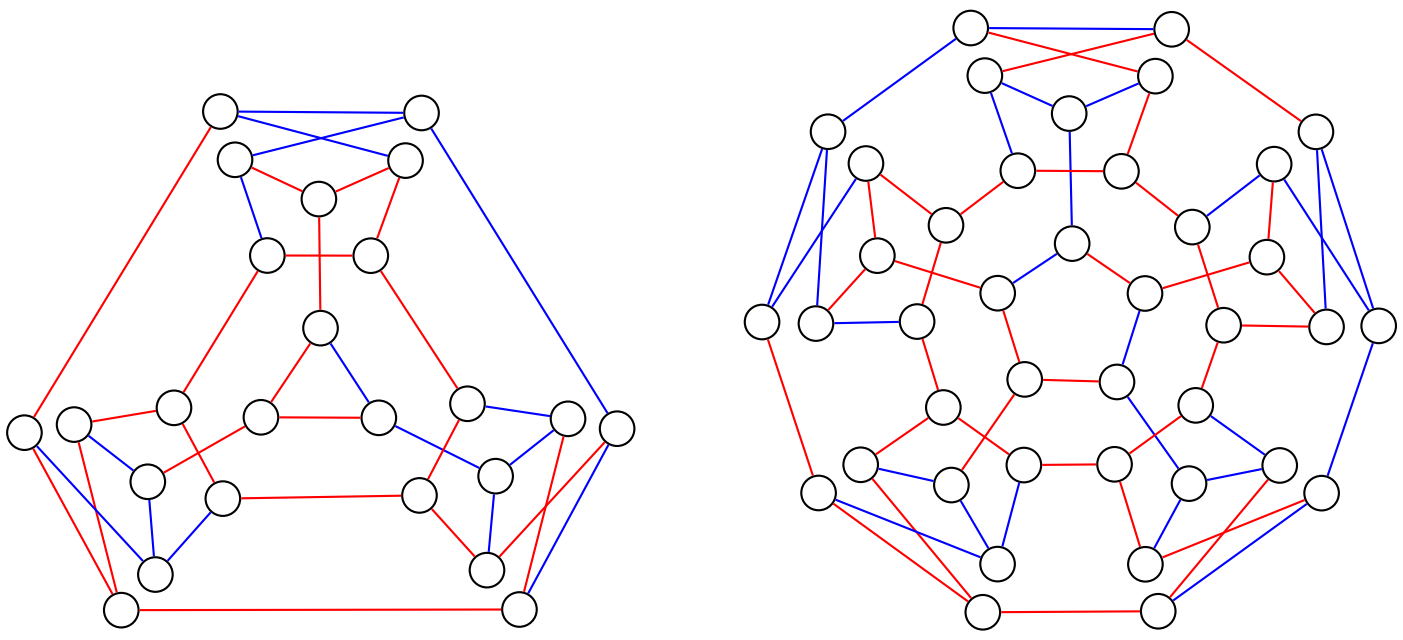
\begin{figure}[h]
  	\begin{center}
  		\begin{tikzpicture}
  		[scale=0.6,auto=left]   
  		\tikzstyle{every node}=[circle, draw, fill=none,
  		inner sep=2.3pt, minimum width=2.3pt]
  		
  	(4.12676,2.63558)
  		\node (a) at (4.12676,2.63558) {}; 
            \node (b) at (2.87973,1.92481) {};
            \node (c) at (3.16825,2.73981) {}; 
            \node (d) at (3.707,1.73925) {};
            \node (e) at (2.06719,2.55517) {}; 
            \node (f) at (2.96343,0.90246) {};
            \node (g) at (1.51972,2.46609) {}; 
            \node (h) at (2.58717,0.50984) {};

            \node (i) at (5.42654,2.62959) {}; 
            \node (j) at (6.71391,1.98656) {};
            \node (k) at (6.40363,2.78467) {}; 
            \node (l) at (5.87443,1.77453) {};
            \node (m) at (7.51204,2.6187) {}; 
            \node (n) at (6.6187,0.951) {};
            \node (o) at (8.05316,2.50986) {}; 
            \node (p) at (6.9765,0.51717) {};

            \node (q) at (4.78363,3.61801) {}; 
            \node (r) at (4.7657,5.04074) {};
            \node (s) at (4.19746,4.41856) {}; 
            \node (t) at (5.33776,4.41672) {};
            \node (u) at (3.84113,5.47376) {}; 
            \node (v) at (5.72083,5.46488) {};
            \node (w) at (3.67963,6.00592) {}; 
            \node (z) at (5.89723,5.98975) {};
  		
  		\foreach \from/\to in {} 
            \draw (\from) -- (\to);

            \draw[red] (a) -- (b);
            \draw[red] (c) -- (d);
            \draw[red] (c) -- (e);
            \draw[blue] (d) -- (f);
            \draw[blue] (b) -- (e);
            \draw[blue] (b) -- (f);
            \draw[red] (e) -- (h);
            \draw[blue] (f) -- (g);
            \draw[red] (g) -- (h);

            \draw[blue] (i) -- (j);
            \draw[red] (l) -- (k);
            \draw[red] (l) -- (n);
            \draw[blue] (k) -- (m);
            \draw[blue] (j) -- (n);
            \draw[blue] (j) -- (m);
            \draw[red] (m) -- (p);
            \draw[red] (n) -- (o);
            \draw[blue] (p) -- (o);

            \draw[red] (q) -- (r);
            \draw[red] (s) -- (t);
            \draw[blue] (s) -- (u);
            \draw[red] (t) -- (v);
            \draw[red] (r) -- (u);
            \draw[red] (r) -- (v);
            \draw[blue] (u) -- (z);
            \draw[blue] (v) -- (w);
            \draw[blue] (w) -- (z);

            \draw[red] (q) -- (a);
            \draw[red] (a) -- (i);
            \draw[blue] (q) -- (i);

            \draw[red] (s) -- (c);
            \draw[red] (d) -- (l);
            \draw[red] (k) -- (t);

            \draw[red] (w) -- (g);
            \draw[red] (h) -- (p);
            \draw[blue] (o) -- (z);

  		
  		\node (a1) at (12.54609,3.05327) {}; 
            \node (b1) at (11.73789,1.88872) {};
            \node (c1) at (11.64923,2.74353) {}; 
            \node (d1) at (12.53691,2.10908) {};
            \node (e1) at (10.73813,2.11219) {}; 
            \node (f1) at (12.24696,1.01743) {};
            \node (g1) at (10.27403,1.80144) {}; 
            \node (h1) at (12.08442,0.48662) {};

            \node (i1) at (13.56354,3.02508) {}; 
            \node (j1) at (14.35756,1.90444) {};
            \node (k1) at (13.53648,2.11738) {}; 
            \node (l1) at (14.43154,2.76702) {};
            \node (m1) at (13.87663,1.01541) {}; 
            \node (n1) at (15.35729,2.10474) {};
            \node (o1) at (14.01806,0.49781) {}; 
            \node (p1) at (15.8189,1.7995) {};

            \node (q1) at (13.87221,4.00028) {}; 
            \node (r1) at (15.21611,4.4006) {};
            \node (s1) at (14.73906,3.65042) {}; 
            \node (t1) at (14.39369,4.732) {};
            \node (u1) at (15.87351,3.63173) {}; 
            \node (v1) at (15.29597,5.42554) {};
            \node (w1) at (16.44828,3.64309) {}; 
            \node (z1) at (15.75647,5.78177) {};

            \node (a2) at (13.06922,4.54981) {}; 
            \node (b2) at (13.03645,5.98317) {};
            \node (c2) at (13.61255,5.34656) {}; 
            \node (d2) at (12.47045,5.35353) {};
            \node (e2) at (13.98679,6.3955) {}; 
            \node (f2) at (12.10684,6.40153) {};
            \node (g2) at (14.16618,6.91193) {}; 
            \node (h2) at (11.95089,6.92611) {};

            \node (i2) at (12.24844,4.00323) {}; 
            \node (j2) at (10.92181,4.41724) {};
            \node (k2) at (11.67857,4.75168) {}; 
            \node (l2) at (11.36006,3.69074) {};
            \node (m2) at (10.79614,5.43265) {}; 
            \node (n2) at (10.24505,3.66862) {};
            \node (o2) at (10.37845,5.78297) {}; 
            \node (p2) at (9.65088,3.68558) {};
  		
  		\foreach \from/\to in {} 
            \draw (\from) -- (\to);
  		
  		\draw[red] (a1) -- (b1);
            \draw[red] (c1) -- (d1);
            \draw[blue] (b1) -- (e1);
            \draw[blue] (b1) -- (f1);
            \draw[red] (e1) -- (c1);
            \draw[blue] (f1) -- (d1);
            \draw[red] (e1) -- (h1);
            \draw[blue] (f1) -- (g1);
            \draw[red] (g1) -- (h1);

            \draw[blue] (i1) -- (j1);
            \draw[red] (k1) -- (l1);
            \draw[red] (k1) -- (m1);
            \draw[blue] (l1) -- (n1);
            \draw[blue] (j1) -- (n1);
            \draw[blue] (j1) -- (m1);
            \draw[red] (m1) -- (p1);
            \draw[red] (n1) -- (o1);
            \draw[blue] (p1) -- (o1);

            \draw[red] (q1) -- (r1);
            \draw[red] (t1) -- (s1);
            \draw[red] (s1) -- (u1);
            \draw[blue] (t1) -- (v1);
            \draw[red] (r1) -- (v1);
            \draw[red] (r1) -- (u1);
            \draw[blue] (v1) -- (w1);
            \draw[blue] (u1) -- (z1);
            \draw[blue] (z1) -- (w1);

            \draw[blue] (a2) -- (b2);
            \draw[red] (c2) -- (d2);
            \draw[red] (c2) -- (e2);
            \draw[blue] (d2) -- (f2);
            \draw[blue] (b2) -- (e2);
            \draw[blue] (b2) -- (f2);
            \draw[red] (f2) -- (g2);
            \draw[red] (e2) -- (h2);
            \draw[blue] (h2) -- (g2);

            \draw[red] (i2) -- (j2);
            \draw[red] (j2) -- (m2);
            \draw[red] (j2) -- (n2);
            \draw[red] (m2) -- (k2);
            \draw[blue] (n2) -- (l2);
            \draw[blue] (m2) -- (p2);
            \draw[blue] (n2) -- (o2);
            \draw[blue] (o2) -- (p2);
            \draw[red] (k2) -- (l2);

            \draw[red] (d2) -- (k2);
            \draw[red] (l2) -- (c1);
            \draw[red] (d1) -- (k1);
            \draw[red] (l1) -- (s1);
            \draw[red] (t1) -- (c2);

            \draw[red] (a2) -- (q1);
            \draw[blue] (a2) -- (i2);
            \draw[red] (i2) -- (a1);
            \draw[red] (a1) -- (i1);
            \draw[blue] (i1) -- (q1);

            \draw[blue] (h2) -- (o2);
            \draw[red] (p2) -- (g1);
            \draw[red] (h1) -- (o1);
            \draw[blue] (p1) -- (w1);
            \draw[red] (z1) -- (g2);

  		\end{tikzpicture}   
  	\end{center}
  	\caption{A $2LI$-coloring of the snarks $G_3$ and $G_5$.}
    	\label{2licoloracaog35}
  \end{figure}

    Let $J_i = \{s_iw_i, t_iz_i,s_it_i\}$. 
    For $i\in \{1,\ldots,k-1\}$, if $i$ is even, we color all the edges of $J_i$ with color $2$; 
    if $i$ is odd, we color the edges $s_iw_i$ and $t_iz_i$ with color $1$, and the edges $s_it_i$ with color $2$. 
    Observe that the edges $s_it_i$ with $i$ odd are isolated on the subgraph induced by the edges colored so far with color $2$.
    We then color the edges $s_it_{i+1}$ with color $2$ when $i$ is odd, 
    and with color $1$ when $i$ is even. 
    Finally, the edges $\{s_0t_0, s_0t_1,s_0w_0\}$ are colored with color $1$ and the edge $t_0z_0$ with color 2 (see Figure~\ref{2licoloracaog35}).
    
    Note that if \(i\) is odd, then \(d_2(v_i) = 3\), while \(d_2(w_i) = 1\), and \(d_2(z_i) = d_2(u_i) = 2\);
    and if \(i\) is even and \(i \neq 0\), then \(d_1(v_i) = 3\), 
    while \(d_1(w_i) = d_2(u_i) = 2\), and \(d_1(z_i) = 1\);
    while if \(i = 0\), \(d_1(v_0) = 1\), and his only neighbor through an edge colored with color 1 is \(u_0\), but \(d_1(u_0) = 3\),
    and \(d_2(v_0) = 2\), but \(d_2(w_0) = 1\) and \(d_2(z_0) = 3\).
    Therefore, \(v_i\) satisfies the locally irregular condition for every \(i\).
    Now, note that \(d_1(s_0) = 3\), while \(d_1(t_0) = d_1(t_{1}) = d_1(w_0) = 2\),
    and hence \(s_0\) satisfies the locally irregular condition.
    Finally, observe that the components of color \(2\)
    are the graph obtained from \(K_{1,3}\) by subdividing one, two, or three edges once;
    and the remaining components of color \(1\) are paths of length~\(2\).
    This proves that the remaining vertices satisfy the locally irregular condition.
\end{proof}

\subsection{Loupekine snarks}\label{sec:loupekine-snarks}

\begin{figure}[ht!]
	\centering
	\begin{subfigure}[b]{0.48\textwidth}
		\centering
		\begin{tikzpicture}[scale=1, auto=left]
		\tikzstyle{every node}=[circle, draw, fill=none, inner sep=2pt, minimum width=2pt]
		\tikzstyle{lbl}=[draw=none, fill=none, font=\tiny, inner sep=1pt]

  		\node[label=:\small ]  (a) at (0.85571,2.3641) {}; 
  		\node[label=:\small ]  (b) at (2.84932,3.43423) {}; 
  		\node[label=:\small ]  (c) at (4.70707,2.31959) {}; 
  		\node[label=:\small ]  (d) at (2.83979,2.51012) {}; 
  		\node[label=:\small ]  (e) at (1.87758,1.92898) {}; 
  		\node[label=:\small ]  (f) at (3.82107,1.90993) {}; 
  		\node[label=:\small ]  (g) at (2.25865,0.93818) {}; 
  		\node[label=:\small ]  (h) at (3.39235,0.93818) {}; 
  		\node[label=:\small ]  (i) at (1.70609,0.18556) {}; 
  		\node[label=:\small ]  (j) at (3.99255,0.19509) {}; 
  		
  		\node[label=:\small ,opacity=0]  (r) at (0.72026,1.77589) {}; 
  		\node[label=:\small ,opacity=0]  (s) at (0.02582,2.49017) {}; 
  		\node[label=:\small ,opacity=0]  (t) at (2.80359,4.21636) {}; 
  		\node[label=:\small ,opacity=0]  (u) at (5.34326,2.49017) {}; 
  		\node[label=:\small ,opacity=0]  (v) at (4.78771,1.81557) {}; 
  		\node[label=:\small ,opacity=0]  (w) at (3.18057,2.94652) {}; 
  		\node[label=:\small ,opacity=0]  (z) at (2.57506,2.93391) {};

  		\draw[dashed] (r) -- (s);
  		\draw[dashed] (s) -- (t);
  		\draw[dashed] (t) -- (u);
  		\draw[dashed] (u) -- (v);
  		\draw[dashed] (v) -- (w);
  		\draw[dashed] (w) -- (z);
  		\draw[dashed] (z) -- (r);
  		
  		\foreach \from/\to in {a/b,a/e,a/i,b/c,b/d,c/f,c/j,d/g,d/h,e/f,e/h,f/g,g/i,h/j,i/j}
  		\draw (\from) -- (\to);
            
		\end{tikzpicture}
		\caption{}
		\label{fig:petersen-graph}
	\end{subfigure}
	\hspace{-0.2cm}
	\begin{subfigure}[b]{0.48\textwidth}
		\centering
		\begin{tikzpicture}[scale=1, auto=left]
		\tikzstyle{every node}=[circle, draw, fill=none, inner sep=2pt, minimum width=2pt]
		\tikzstyle{lbl}=[draw=none, fill=none, font=\tiny, inner sep=1pt]

  		\node[label=:\small $s_i$]  (k) at (7.76979,3.01714) {}; 
  		\node[label=:\small $z_i$]  (l) at (6.71179,2.41733) {}; 
  		\node[label=:\small $t_i$]  (m) at (8.78614,2.44232) {}; 
  		\node[label=left:\small $y_i$]  (n) at (7.14499,1.39265) {}; 
  		\node[label=right:\small $u_i$]  (o) at (8.33628,1.40098) {}; 
  		\node[label=below:\small $x_i$]  (p) at (6.56183,0.64288) {}; 
  		\node[label=below:\small $v_i$]  (q) at (8.94283,0.63237){}; 

  		\foreach \from/\to in {k/n,k/o,l/m,l/o,m/n,n/p,o/q,p/q}
  		\draw (\from) -- (\to);
        
		\end{tikzpicture}
		\caption{}
		\label{fig:loupekine-block}
	\end{subfigure}

	\caption{\subref{fig:petersen-graph} and~\subref{fig:loupekine-block} illustrate, respectively, the Petersen Graph and the Loupekine block $B_i$.}
	\label{grafopetersenebloco}
\end{figure}
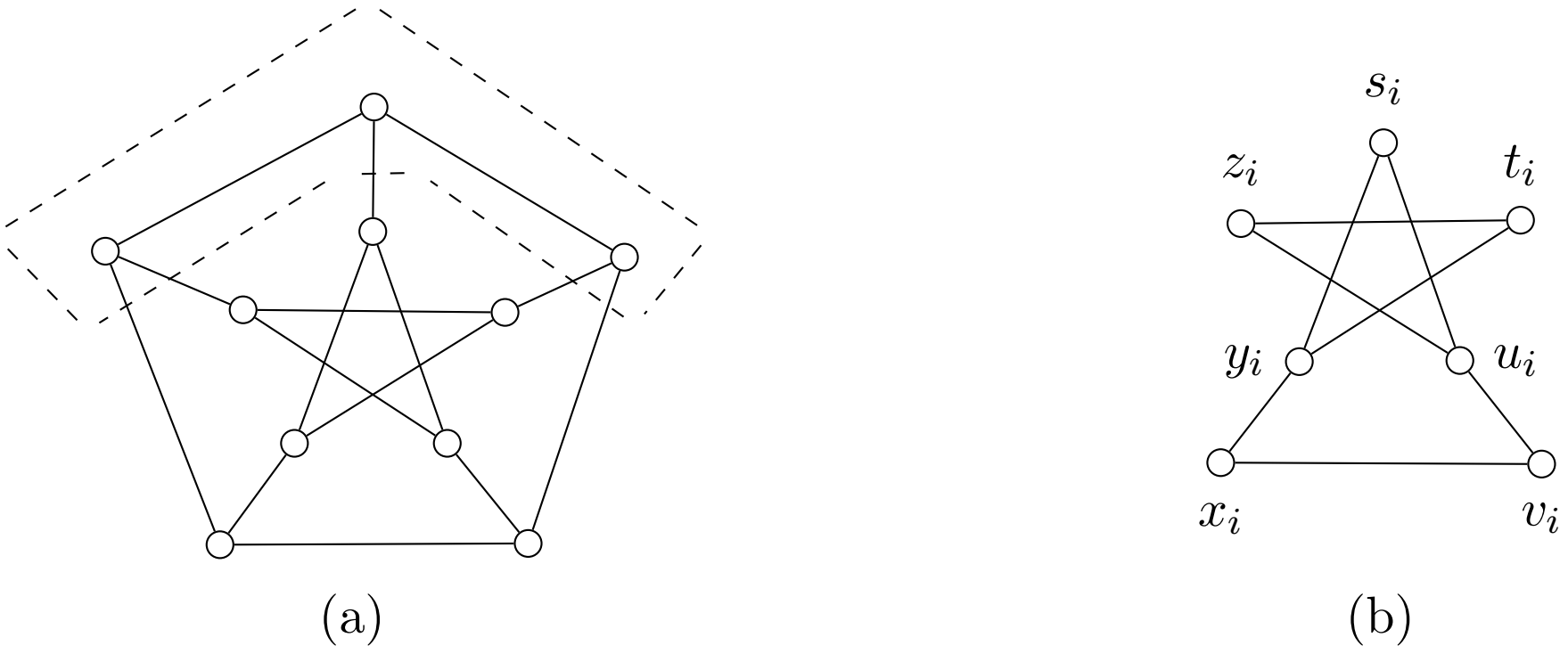

In this section we explore the family of Loupekine snarks as presented in~\cite{de2010colorac}.
We observe that the family of Loupekine snarks
as introduced by F. Loupekine in 1976 is more general~\cite{loupekine1995approaches}. 
Here, a \emph{Loupekine snark} of order $k$ (where $k \geq 3$ is an odd integer) is a graph with $n = 7k+1$ vertices
constructed recursively as follows.
Let $P$ be the Petersen graph,
and fix the standard representation of \(P\)
with an internal and an external cycle (see Figure~\ref{grafopetersenebloco}\subref{fig:petersen-graph}). 
The \emph{Loupekine block} $B_i$
is the graph obtained from \(P\) by removing three consecutive vertices of its external cycle.
More specifically, we have $V(B_i)=\{s_i,t_i,u_i,v_i,x_i,y_i,z_i\}$, where $E(B_i)=\{u_iv_i,v_ix_i,x_iy_i,y_it_i,t_iz_i,z_iu_i,u_is_i,s_iy_i\}$ (see Figure~\ref{grafopetersenebloco}\subref{fig:loupekine-block}).

Given two blocks $B_p$ and $B_q$, with \(p\neq q\), we define the set of connecting edges between $B_p$ and $B_q$ as $E_{p,q} = \{t_p z_q, v_p x_q\}$. 
The first Loupekine snark, denoted by $LO_3$, is the graph obtained from the blocks $B_0$, $B_1$, and $B_2$ by adding the connecting edges sets $E_{0,1}$, $E_{1,2}$, and $E_{2,0}$, together with a new vertex $a$ and the edges $as_0$, $as_1$, and $as_2$.

\begin{figure}[h]
  	\begin{center}
  		\begin{tikzpicture}
  		[scale=1.2,auto=left]   
  		\tikzstyle{every node}=[circle, draw, fill=none,
  		inner sep=2.3pt, minimum width=2.3pt]

  		\node  (v1) at (2.08055,3.75159) {};
  		\node  (x1) at (2.96091,3.75537) {};
  		\node  (u1) at (2.2997,3.48333) {};
  		\node  (y1) at (2.7361,3.48522) {};
  		\node  (t1) at (2.13345,3.09605) {};
  		\node  (z1) at (2.9,3.1) {};
  		\node  (s1) at (2.51695,2.88068) {};
  		
  		\node  (v2) at (0.64408,0.13471) {};
  		\node (x2) at (0.27488,0.92213) {};
  		\node  (u2) at (0.79216,0.45319) {};
  		\node (y2) at (0.60959,0.8447) {};
  		\node (t2) at (1.21206,0.45319) {};
  		\node (z2) at (0.89967,1.151) {};
  		\node (s2) at (1.25872,0.90352) {};
  		
  		\node  (x3) at (4.38907,0.15489) {};
  		\node  (u3) at (4.41965,0.86393) {};
  		\node (y3) at (4.23058,0.47743) {};
  		\node (t3) at (4.13048,1.16423) {};
  		\node (z3) at (3.8274,0.49412) {};
  		\node (s3) at (3.76423,0.9089) {};
  		\node (v3) at (4.75054,0.94178) {};
  		
  		\node (v4) at (1.10732,1.63849) {};
  		\node (x4) at (1.10597,2.50541) {};
  		\node (u4) at (1.37796,1.86154) {};
  		\node (y4) at (1.37796,2.28684) {};
  		\node (t4) at (1.76459,1.69499) {};
  		\node (z4) at (1.76162,2.44744) {};
  		\node  (s4) at (1.9817,2.06676) {};

  		\node (v5) at (3.98404,2.49296) {};
  		\node (x5) at (3.9813,1.63941) {};
  		\node (u5) at (3.72331,2.28163) {};
  		\node (y5) at (3.71508,1.86172) {};
  		\node (t5) at (3.3281,2.44905) {};
  		\node (z5) at (3.34182,1.69705) {};
  		\node (s5) at (3.11677,2.06756) {};

  		\node (a) at (2.51874,1.3356) {};
  		\textbf{}
  		
  		\draw[red] (v1) -- (x1);
  		\draw[red] (x1) -- (v5);
  		\draw[red] (x5) -- (v3);
  		\draw[red] (v3) -- (x3);
  		\draw[red] (x3) -- (v2);
  		\draw[blue] (v2) -- (x2);
  		\draw[red] (x2) -- (v4);
  		\draw[blue] (v4) -- (x4);
  		\draw[red] (x4) -- (v1);
  		\draw[red] (x1) -- (y1);
  		\draw[blue] (v5) -- (u5);
  		\draw[red] (x3) -- (y3);
  		\draw[blue] (x2) -- (y2);
  		\draw[blue] (x4) -- (y4);
  		\draw[red] (y1) -- (t1);
  		\draw[red] (t1) -- (z1);
  		\draw[blue] (u5) -- (s5);
  		\draw[blue] (u5) -- (z5);
  		\draw[red] (t3) -- (z3);
  		\draw[red] (t3) -- (y3);
  		\draw[blue] (t2) -- (z2);
  		\draw[blue] (t2) -- (y2);
  		\draw[blue] (t4) -- (y4);
  		\draw[red] (z2) -- (t4);
  		\draw[red] (z4) -- (t1);
  		\draw[red] (z1) -- (t5);
  		\draw[red] (z5) -- (t3);
  		\draw[red] (z3) -- (t2);
  		\draw[red] (a) -- (s1);
  		\draw[red] (a) -- (s2);
  		\draw[red] (a) -- (s3);
  		\draw[red] (s4) -- (s5);
  		\draw[blue] (z4) -- (t4);

  		\draw[blue] (v1) -- (u1);
  		\draw[blue] (u1) -- (s1);
  		\draw[blue] (u1) -- (z1);
  		\draw[blue] (s1) -- (y1);
  		\draw[red] (s4) -- (u4);
  		\draw[red] (u4) -- (v4);
  		\draw[red] (u4) -- (z4);
  		\draw[blue] (s4) -- (y4);
  		\draw[red] (u2) -- (v2);
  		\draw[red] (u2) -- (z2);
  		\draw[red] (u2) -- (s2);
  		\draw[blue] (s2) -- (y2);
  		\draw[blue] (u3) -- (v3);
  		\draw[blue] (u3) -- (s3);
  		\draw[blue] (u3) -- (z3);
  		\draw[blue] (s3) -- (y3);
  		\draw[blue] (x5) -- (v5);
  		\draw[red] (y5) -- (x5);
  		\draw[red] (y5) -- (t5);
  		\draw[blue] (y5) -- (s5);
  		\draw[red] (t5) -- (z5); 		
  	

  		\end{tikzpicture}   
  	\end{center}
  	\caption{A $2LI$-coloring of the snark $LO_5$.} 
  	\label{2licoloracaosnarklo5}
  \end{figure}
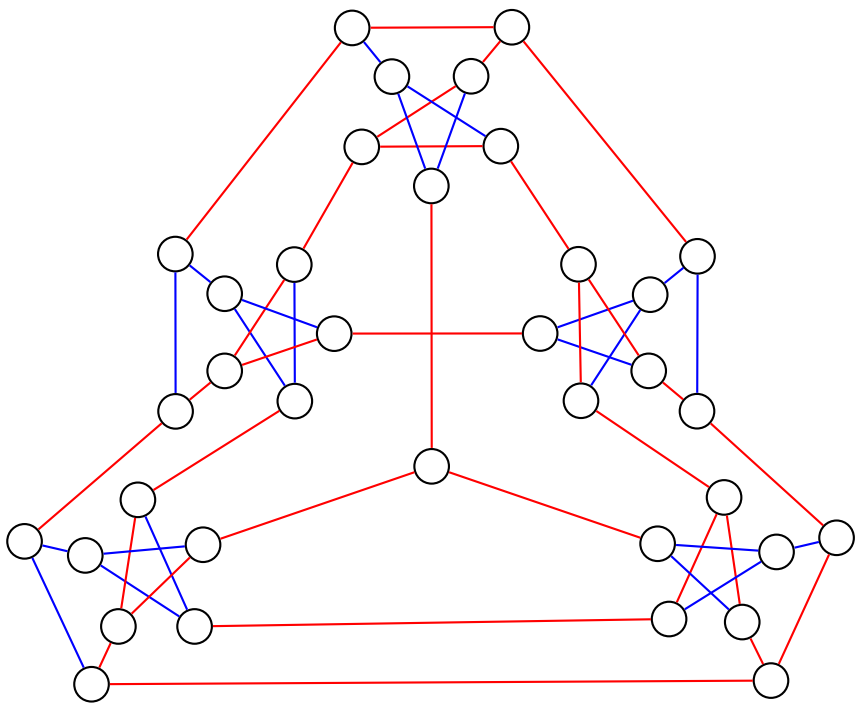

For each odd integer $i \geq 5$, we define the \emph{linking graph} $L_i$ as the union of blocks $B_{i-2}$ and $B_{i-1}$ connected by the edge $s_{i-2}s_{i-1}$.
A Loupekine snark \(LO_i\) of order \(i\) is then obtained recursively from 
a Loupekine snark $LO_{i-2}$ of order \(i-2\) and $L_i$ as follows: 
Choose two pairs \((p,q)\) and \((p',q')\) of indices such that \(E_{p,q}, E_{p',q'} \subseteq E(LO_{i-2})\) and \(\{p,q\} \neq \{p',q'\}\).
Now, \(LO_i\) is the graph in which
(i) $V(LO_i) = V(LO_{i-2}) \cup V(L_i)$ and 
(ii) $E(LO_i) = (E(LO_{i-2}) \setminus E_i^{out}) \cup E(L_i) \cup E_i^{in}$, 
where $E_i^{out} = E_{p,q} \cup E_{p',q'}$ 
and $E_i^{in} = E_{p,i-2}\cup E_{i-2,q}\cup E_{p',i-1}\cup E_{i-1,q'}$.
In other words, we ``fit'' \(B_{i-2}\) between \(B_p\) and \(B_q\)
and \(B_{i-1}\) between \(B_{p'}\) and \(B_{q'}\).
In particular, the \(LO_i\) consists of Loupekine blocks connected in a cyclic manner
by adding a suitable graph to ``fix'' the degree of the \(s\)-vertices.
In the general Loupekine snark this suitable graph may be any graph that yields a cubic graph,
i.e., a graph consisting of vertices of degree \(3\) and \(i\) vertices of degree \(1\).
For example, in Figure~\ref{2licoloracaosnarklo5}, 
$LO_5$ is obtained from $LO_3$ and $L_5$ by taking
$E_5^{out}=E_{0,1}\cup E_{2,0}$ and $E_5^{in} =
E_{0,3}\cup E_{3,1}\cup E_{2,4}\cup E_{4,0}$. 
Hence, $V(LO_5)=V(LO_3)\cup V(L_5)$ and $E(LO_5) =
\bigl(E(LO_3)\setminus E_5^{out}\bigr)
\cup E(L_5)\cup E_5^{in}$,
and the suitable graph has one vertex of degree \(3\) and five vertices of degree \(1\).

\begin{theorem}\label{theorem:loupekinesnark2LI}
    If $G$ is a Loupekine snark, then $\chi'_{irr}(G) = 2$.
\end{theorem}

\begin{proof}
    Let \(k\geq 3\), be an odd integer,
    and let $G$ be a Loupekine snark of order $k$
    with blocks $B_0, \ldots, B_{k-1}$, 
    whose indices match the recursive construction above.
    We color $G$ as follows.
    For $i \in \{0,\ldots,k-1\}$, consider the edge sets
    $P_i = \{t_iz_i, t_iy_i, x_iy_i, x_iv_i\}$ (that induce the path \(z_it_iy_ix_iv_i\)) 
    and $Q_i = \{u_is_i, u_iz_i, u_iv_i\}$ (the edges incident to \(u_i\)).
    If $i$ is even, we color the edges of $P_i$ with color $1$ and the edges of $Q_i$ with color $2$;
    if $i$ is odd, we color the edges of $P_i$ with color $2$ and the edges of $Q_i$ with color $1$.
    The edge $s_iy_i$ is colored with color $2$ for every $i$.
  Let $R$ be the set of remaining edges of $G$, that is,
  all the connecting edges (the edges of the form $t_pz_q$ or $v_px_q$),
  the edges incident to \(a\),
  and the edges joining \(s\)-vertices, added in the recursive step inside the linking graph
  when $i \geq 5$ (see Figure~\ref{fig:remaningedgesR}).
  The edges of $R$ are colored with color $1$.

    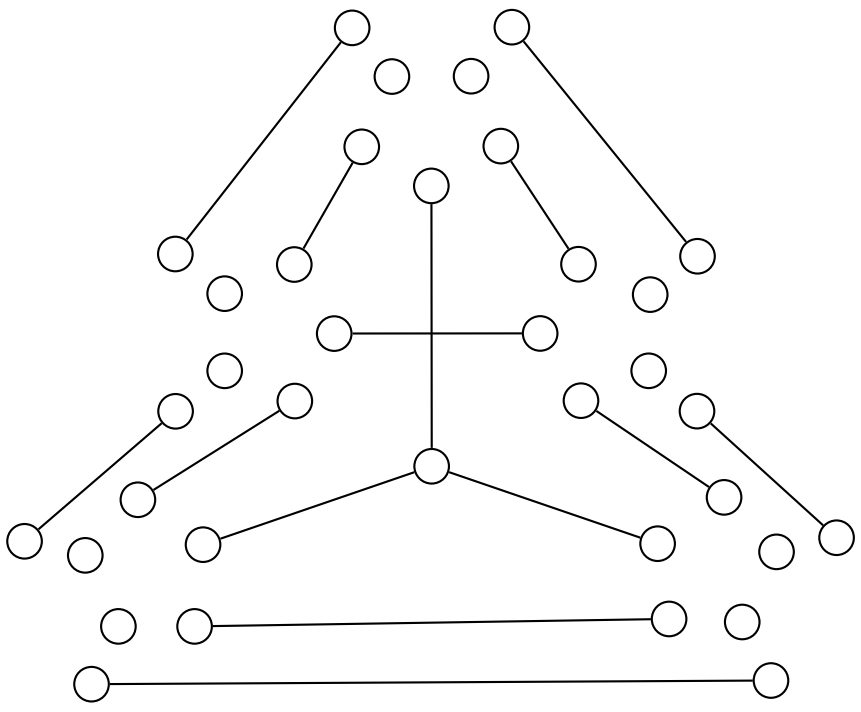
\begin{figure}[h]
  	\begin{center}
  		\begin{tikzpicture}
  		[scale=1.2,auto=left]   
  		\tikzstyle{every node}=[circle, draw, fill=none,
  		inner sep=2.3pt, minimum width=2.3pt]

  		\node  (v1) at (2.08055,3.75159) {};
  		\node  (x1) at (2.96091,3.75537) {};
  		\node  (u1) at (2.2997,3.48333) {};
  		\node  (y1) at (2.7361,3.48522) {};
  		\node  (t1) at (2.13345,3.09605) {};
  		\node  (z1) at (2.9,3.1) {};
  		\node  (s1) at (2.51695,2.88068) {};
  		
  		\node  (v2) at (0.64408,0.13471) {};
  		\node (x2) at (0.27488,0.92213) {};
  		\node  (u2) at (0.79216,0.45319) {};
  		\node (y2) at (0.60959,0.8447) {};
  		\node (t2) at (1.21206,0.45319) {};
  		\node (z2) at (0.89967,1.151) {};
  		\node (s2) at (1.25872,0.90352) {};
  		
  		\node  (x3) at (4.38907,0.15489) {};
  		\node  (u3) at (4.41965,0.86393) {};
  		\node (y3) at (4.23058,0.47743) {};
  		\node (t3) at (4.13048,1.16423) {};
  		\node (z3) at (3.8274,0.49412) {};
  		\node (s3) at (3.76423,0.9089) {};
  		\node (v3) at (4.75054,0.94178) {};
  		
  		\node (v4) at (1.10732,1.63849) {};
  		\node (x4) at (1.10597,2.50541) {};
  		\node (u4) at (1.37796,1.86154) {};
  		\node (y4) at (1.37796,2.28684) {};
  		\node (t4) at (1.76459,1.69499) {};
  		\node (z4) at (1.76162,2.44744) {};
  		\node  (s4) at (1.9817,2.06676) {};

  		\node (v5) at (3.98404,2.49296) {};
  		\node (x5) at (3.9813,1.63941) {};
  		\node (u5) at (3.72331,2.28163) {};
  		\node (y5) at (3.71508,1.86172) {};
  		\node (t5) at (3.3281,2.44905) {};
  		\node (z5) at (3.34182,1.69705) {};
  		\node (s5) at (3.11677,2.06756) {};

  		\node (a) at (2.51874,1.3356) {};
        
  		\draw (x1) -- (v5);
  		\draw (x5) -- (v3);
  		\draw (x3) -- (v2);
  		\draw (x2) -- (v4);
  		\draw (x4) -- (v1);
  		\draw (z2) -- (t4);
  		\draw (z4) -- (t1);
  		\draw (z1) -- (t5);
  		\draw (z5) -- (t3);
  		\draw (z3) -- (t2);
  		\draw (a) -- (s1);
  		\draw (a) -- (s2);
  		\draw (a) -- (s3);
  		\draw (s4) -- (s5);

  		\end{tikzpicture}   
  	\end{center}
  	\caption{The set of remaining edges $R$ of the graph $LO_5$.} 
  	\label{fig:remaningedgesR}
  \end{figure}

  In what follows, given a vertex \(w\in V(G)\) and \(c\in \{1,2\}\),
  we write \(d_c(w) \in \{\alpha^o,\beta^e\}\) to denote that 
  \(d_c(w) = \alpha\) if \(w\in B_i\) for odd \(i\), 
  and \(d_c(w) = \beta\) if \(w\in B_i\) for even \(i\).
  By construction, if \(i\in [k]\), we have 
  \[
  d_1(t_i) \in \{3^e,1^o\}, \qquad
  d_1(u_i) \in \{0^e,3^o\}, \qquad
  d_1(v_i) = 2, \qquad
  d_1(x_i) \in \{3^e,1^o\},
  \]
  \[
  d_1(y_i) \in \{2^e,0^o\}, \qquad
  d_1(z_i) = 2, \qquad\text{ and }\qquad
  d_1(s_i) \in \{1^e,2^o\}.
  \]
  To show that this coloring satisfies the locally irregular coloring, 
  it suffices to show that for each edge \(ww'\) colored with color \(c\),
  we have that \(d_c(w)\neq d_c(w')\).
  We start analizing the edges in \(R\), which are colored with color \(1\).
  For an edge of the form \(t_pz_q\), we have that \(d_1(t_p)\) is odd, while \(d_1(z_q) = 2\).
  For an edge of the form \(v_px_q\), we have that \(d_1(v_p) = 2\), while \(d_1(x_q)\) is odd.
  For an edge of the form \(s_ps_q\), we have that \(p\) and \(q\) have distinct parities. 
  Without loss of generality, assume that \(p\) is even and \(q\) is odd.
  Then \(d_1(s_p) = 1\), while \(d_1(s_q) = 2\).
  This shows that every edge in \(R\) satisfies the locally irregular property.

\begin{figure}[H]
	\centering
	\begin{subfigure}[b]{0.48\textwidth}
		\centering
		\begin{tikzpicture}[scale=1, auto=left]
		\tikzstyle{every node}=[circle, draw, fill=none, inner sep=2pt, minimum width=2pt]
		\tikzstyle{lbl}=[draw=none, fill=none, font=\tiny, inner sep=1pt]

  		\node[label=:\small $s_i$]  (k) at (7.76979,3.01714) {}; 
  		\node[label=:\small $z_i$]  (l) at (6.71179,2.41733) {}; 
  		\node[label=:\small $t_i$]  (m) at (8.78614,2.44232) {}; 
  		\node[label=left:\small $y_i$]  (n) at (7.14499,1.39265) {}; 
  		\node[label=right:\small $u_i$]  (o) at (8.33628,1.40098) {}; 
  		\node[label=below:\small $x_i$]  (p) at (6.56183,0.64288) {}; 
  		\node[label=below:\small $v_i$]  (q) at (8.94283,0.63237){};

  		\foreach \from/\to in {} 
            \draw (\from) -- (\to);
  		
  		    \draw[blue] (k) -- (n);
            \draw[blue] (k) -- (o);
            \draw[red] (l) -- (m);
            \draw[blue] (l) -- (o);
            \draw[red] (m) -- (n);
            \draw[red] (n) -- (p);
            \draw[blue] (o) -- (q);
            \draw[red] (p) -- (q);
            
		\end{tikzpicture}
		\caption{}
		\label{fig:loupekine-even-block-bi}
	\end{subfigure}
	\hspace{-0.2cm}
	\begin{subfigure}[b]{0.48\textwidth}
		\centering
		\begin{tikzpicture}[scale=1, auto=left]
		\tikzstyle{every node}=[circle, draw, fill=none, inner sep=2pt, minimum width=2pt]
		\tikzstyle{lbl}=[draw=none, fill=none, font=\tiny, inner sep=1pt]
  		\node[label=:\small $s_i$]  (k) at (7.76979,3.01714) {}; 
  		\node[label=:\small $z_i$]  (l) at (6.71179,2.41733) {}; 
  		\node[label=:\small $t_i$]  (m) at (8.78614,2.44232) {}; 
  		\node[label=left:\small $y_i$]  (n) at (7.14499,1.39265) {}; 
  		\node[label=right:\small $u_i$]  (o) at (8.33628,1.40098) {}; 
  		\node[label=below:\small $x_i$]  (p) at (6.56183,0.64288) {}; 
  		\node[label=below:\small $v_i$]  (q) at (8.94283,0.63237){};

  		\foreach \from/\to in {} 
            \draw (\from) -- (\to);
  		
  		    \draw[red] (k) -- (n);
            \draw[red] (k) -- (o);
            \draw[blue] (l) -- (m);
            \draw[red] (l) -- (o);
            \draw[blue] (m) -- (n);
            \draw[blue] (n) -- (p);
            \draw[red] (o) -- (q);
            \draw[blue] (p) -- (q);
            
		\end{tikzpicture}
		\caption{}
		\label{fig:loupekine-odd-block-bi}
	\end{subfigure}

	\caption{\subref{fig:loupekine-even-block-bi} and~\subref{fig:loupekine-odd-block-bi} illustrate the coloring of the block $B_i$ for, respectively, even and odd $i$.}
	\label{fig:loupekine_color12}
\end{figure}
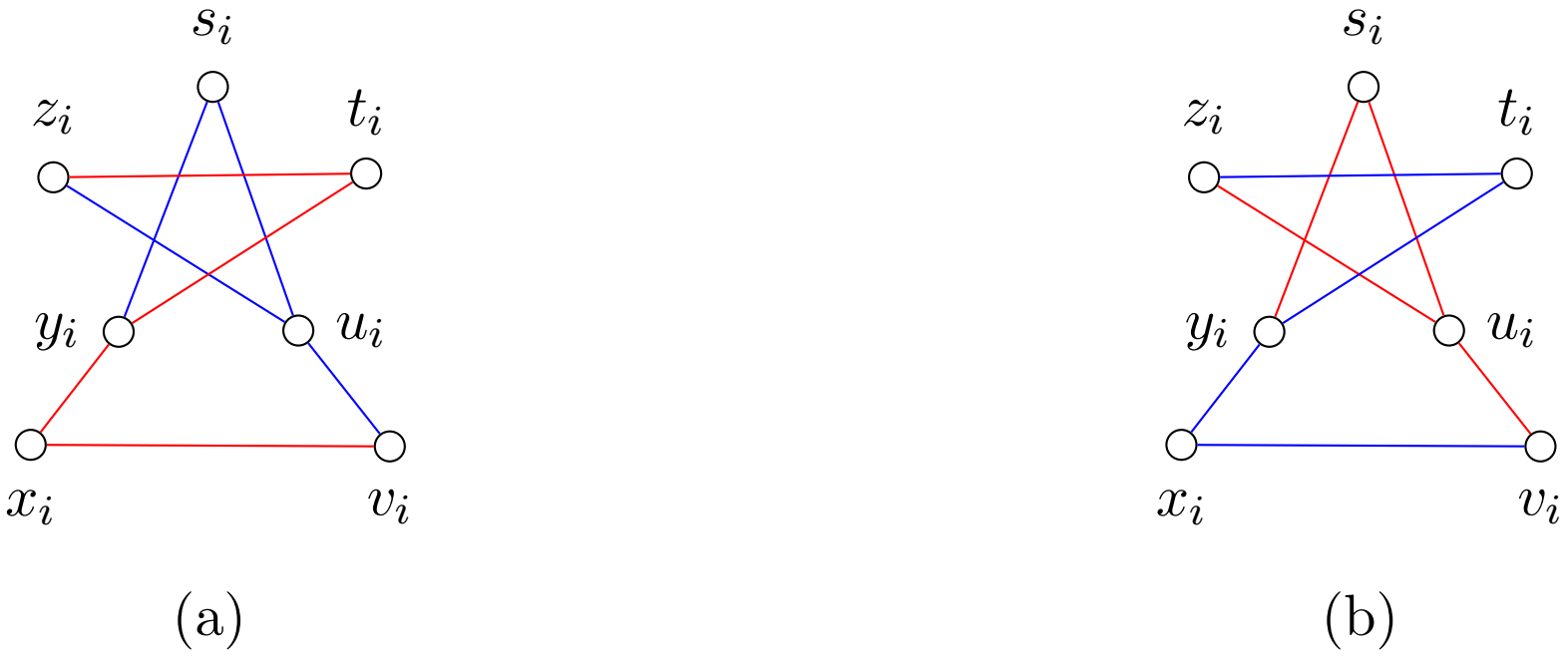

  Let \(w\) be a vertex in a block \(B_i\) 
  (see Figure~\ref{fig:loupekine_color12})
  Observe that, since all of the edges of \(R\) are colored with color \(1\),
  then \(d_2(w) = d_{B_i}(w)\).
  Now, fix a block \(B_i\) and let \(B_i^c\) be the subgraph of \(B_i\) 
  colored with color \(c\in\{1,2\}\).
  If \(i\) is even, then \(B_i^1\) is the path \(z_it_iy_ix_iv_i\), 
  whose degrees in color \(1\) (in \(G\)) are, respectively, \(2\), \(3\), \(2\), \(3\), \(2\);
  and \(B_i^2\) is the graph obtained from \(K_{1,3}\) by subdividing one edge, which is a locally irregular graph.
  If \(i\) is odd, then \(B_i^1\) is a copy of \(K_{1,3}\) 
  whose leaves have degree \(2\) in \(G\);
  and \(B_i^2\) is the graph obtained from \(K_{1,3}\) by subdividing two edges,
  which is a locally irregular graph.
  This concludes the proof.
\end{proof}

\newcommand{\blanusa}{{Blanu\v{s}a}}

\subsection{\blanusa{} snarks}\label{sec:blanusa-snarks}
In this section, indices are \emph{not} taken modulo \(k\) due to a special initial block of index 0.
Throughout this section we perform the following operation.
Suppose that \(P\) is a path containing the subpath \(abc\)
such that \(d_P(a) = d_P(c) = 2\).
By \emph{adding} a tree \(T\) \emph{at \(b\)} we mean identifying 
a leaf of \(T\) with \(b\). 
Note that \(b\) becomes a vertex with degree \(3\).
This operation is be performed in the cases \(T\)
is either a single edge, a path of length 2, or the graph obtained from \(K_{1,3}\) by subdividing one edge.
In the two first cases, choosing a leaf causes no confusion (with respect to the local irregularity).
In the last case, the leaf chosen is the only leaf whose neighbor has degree 2 (i.e., was obtained from the subdivision).
Observe that in all cases, all the edges of \(T\) satisfy the local irregularity condition.

\begin{figure}
	\centering
	\begin{subfigure}[b]{0.48\textwidth}
		\centering
		\begin{tikzpicture}[scale=0.4, auto=left]
		\tikzstyle{every node}=[circle, draw, fill=none, inner sep=2pt, minimum width=2pt]
		\tikzstyle{lbl}=[draw=none, fill=none, font=\tiny, inner sep=1pt]

 		\node[label=: \small$a_i$]  (a) at (0,4){};
  		\node[label=: \small$b_i$]  (b) at (3,4) {};
  		\node[label=: \small$c_i$]  (c) at (6,4) {};
  		\node[label=right: \small$d_i$]  (d) at (6,1) {};
  		\node[label=below: \small$e_i$]  (e) at (6,-2) {};
  		\node[label=below: \small$f_i$]  (f) at (3,-2) {};
  		\node[label=below: \small$g_i$]  (g) at (0,-2) {};
  		\node[label=left: \small$h_i$]  (h) at (0,1) {};

  		\foreach \from/\to in {a/b,a/h,b/c,b/f,c/d,d/e,d/h,e/f,f/g,g/h}
  		\draw (\from) -- (\to);

		\end{tikzpicture}
		\caption{}
		\label{fig:petersenblock}
	\end{subfigure}
	\hspace{0.3cm}
	\begin{subfigure}[b]{0.48\textwidth}
		\centering
		\begin{tikzpicture}[scale=0.7, auto=left]
		\tikzstyle{every node}=[circle, draw, fill=none, inner sep=2pt, minimum width=2pt]
		\tikzstyle{lbl}=[draw=none, fill=none, font=\tiny, inner sep=1pt]

        \node[label=above: \small$p$ ]  (a) at (3.59805,3.77158) {};
  		\node[label=above: \small$q$ ]  (b) at (1.39175,3.76256) {};
  		\node[label=left: \small$a_0$ ]  (c) at (1.39626,2.66617) {};
  		\node[label=315: \small$b_0$ ]  (d) at (2.50285,2.66279) {};
  		\node[label=right: \small$c_0$ ]  (e) at (3.59989,2.67533) {};
        \node[label=right: \small$d_0$ ]  (g) at (3.61533,1.57374) {};
        \node[label=below: \small$e_0$ ]  (j) at (3.59105,0.46179) {};
        \node[label=below: \small$f_0$ ]  (i) at (2.48449,0.47095) {};
        \node[label=below: \small$g_0$ ]  (h) at (1.39466,0.45351) {};
  		\node[label=left: \small$h_0$ ]  (f) at (1.39466,1.57386) {};

  		\draw[red]  (h) to [bend left = 75] (b);
  		\draw[red]  (a) to [bend left = 75] (j);

  		\foreach \from/\to in {}
  		\draw (\from) -- (\to);

        \draw[red] (a) -- (b);
        \draw[blue] (a) -- (c);
        \draw[red] (b) -- (e);
        \draw[blue] (c) -- (f);
        \draw[red] (c) -- (d);
        \draw[red] (d) -- (i);
        \draw[red] (d) -- (e);
        \draw[blue] (e) -- (g);
        \draw[blue] (f) -- (g);
        \draw[blue] (f) -- (h);
        \draw[red] (g) -- (j);
        \draw[blue] (h) -- (i);
        \draw[red] (i) -- (j);

		\end{tikzpicture}
		\caption{}
		\label{fig:snarkbf0}
	\end{subfigure}
	\caption{\subref{fig:petersenblock} and \subref{fig:snarkbf0} illustrate, respectively, the Petersen block, and a $2LI$-coloring of the snark $BF_0$.}
	\label{fig:petersenblock&snarkbf0}
\end{figure}
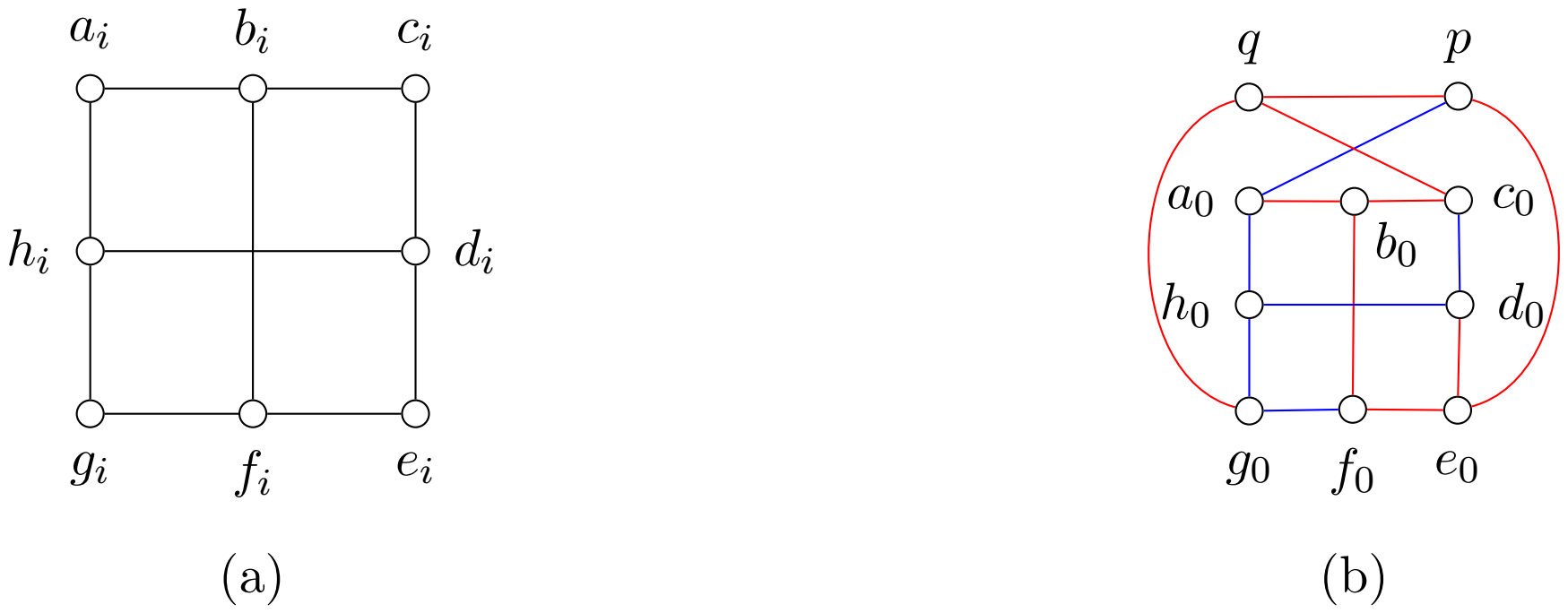

We explore the family of \blanusa{} snarks as presented in~\cite{de2010colorac}.
\blanusa{} snarks families $1$ and $2$ were introduced by J. Watkins in 1983~\cite{watkins1983construction} (see also~\cite{watkins1991survey,watkins1989snarks}),
and a more complete review can be found in~\cite{de2010colorac}.
We present an alternative constrution. 
Here, given \(i\in\mathbb{N}\),
a \emph{Petersen block} \(P_i\) is the graph obtained from the Petersen graph by removing two adjacent vertices.
It is not hard to check that \(P_i\) consists of the cycle \(a_ib_ic_id_ie_if_ig_ih_i\)
together with the edges \(b_if_i\) and \(d_ih_i\)  (see Figure~\ref{fig:petersenblock&snarkbf0}\subref{fig:petersenblock}).
Let $k\geq 0$ be a positive integer. 
The snark of the family \emph{\blanusa{} $1$} of order $k$, denoted by $BF_k$, is a graph with $8k+10$ vertices,
obtained as follows.
Consider the Petersen blocks \(P_0,\ldots,P_k\) whose vertices are labeled as above.
Then \(BF_k\) is obtained from the edge \(pq\) and \(\bigcup_{i=0}^k P_i\) by adding the edges \(pa_0,qc_0, pe_k,qg_k\),
and for each \(i\geq 1\), the edges \(g_{i-1}c_i,e_{i-1}a_i\).
In particular, $BF_0$, is the Petersen graph (see Figure~\ref{fig:petersenblock&snarkbf0}\subref{fig:snarkbf0}). 

\begin{theorem}\label{theorem:blanusa1snark2LI}
    If $G$ is a snark of the family Blanusa $1$, then $\chi'_{irr}(G) = 2$.
\end{theorem}

\begin{proof}
Let \(k\in \mathbb{N}\) with \(k\geq 0\),
and let \(G = BF_k\).
We color $G$ as follows. 
The edges $pq$, $a_0b_0$, $b_0c_0$, $b_0f_0$, $e_0f_0$, $d_0e_0$, and $qc_0$ are colored with color $1$,
and to the edges $pa_0$, $a_0h_0$, $d_0h_0$, $g_0h_0$, $c_0d_0$, and $f_0g_0$ are colored with color $2$. 
If \(k = 0\),
then we color the edges $pe_0$ and $qg_0$ with color $1$.
Note that 
the subgraph induced by color \(1\) is the graph obtained from the cycle \(pqc_0b_0f_0e_0p\) by adding the edges \(a_0b_0\), \(d_0e_0\), and \(g_0q\); and
the subgraph induced by color \(2\) is the graph obtained from \(K_{1,3}\) by subdividing each edge precisely once.
Since these graphs are locally irregular, this gives the desired coloring (see Figure~\ref{fig:petersenblock&snarkbf0}\subref{fig:snarkbf0}).

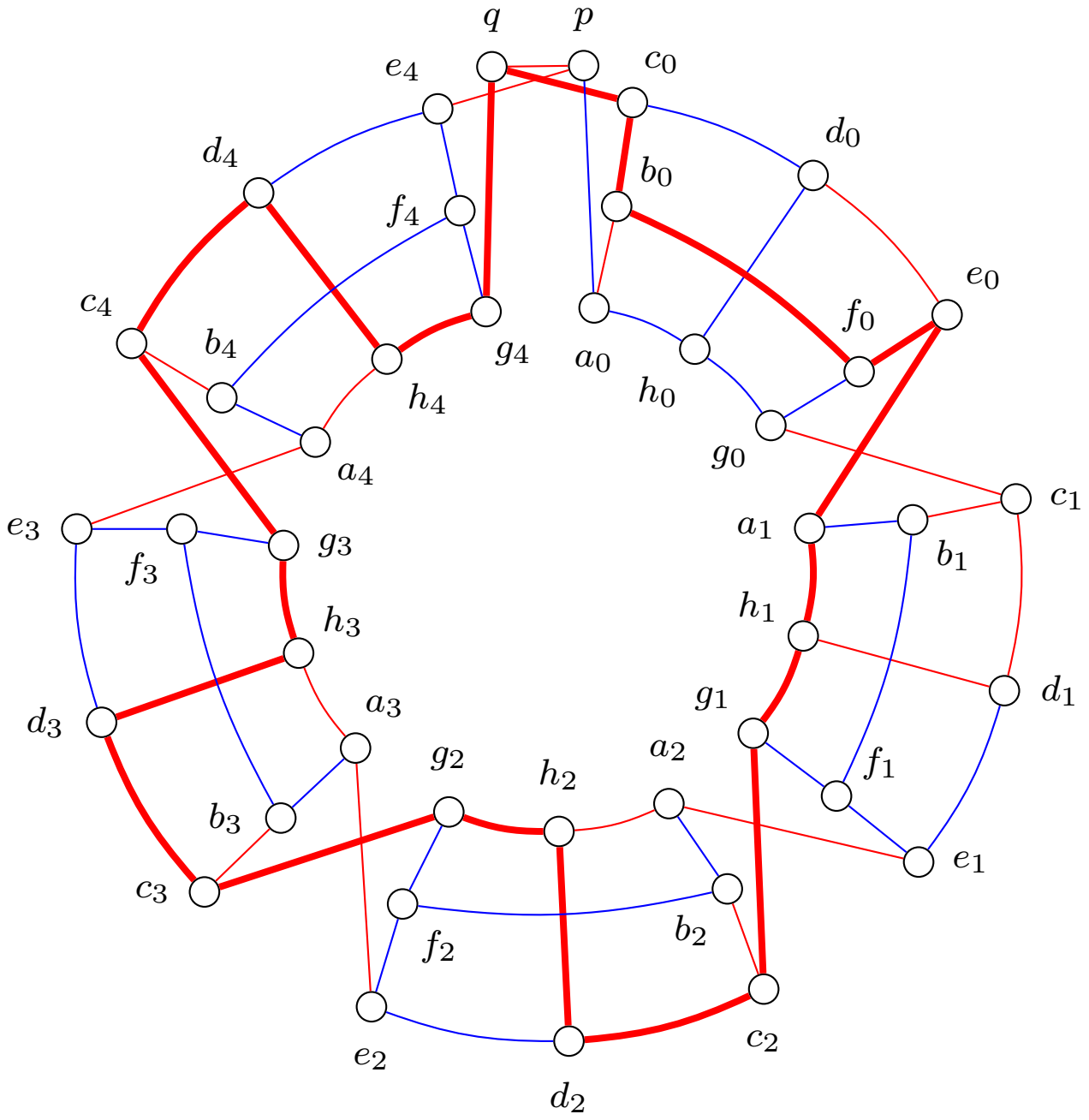
\begin{figure}[h]
  	\begin{center}
  		\begin{tikzpicture}
  		[scale=0.9,auto=left]   
  		\tikzstyle{every node}=[circle, draw, fill=none,
  		inner sep=2.3pt, minimum width=2.3pt]

        
  		\node[label=: \scriptsize $q$] (a) at (4.09341,8.9178) {}; 
        \node[label=: \scriptsize $p$] (b) at (4.88088,8.92757) {};

        \node[label=below: \scriptsize $a_0$] (c) at (4.97083,6.84834) {};
        \node[label=30: \scriptsize $b_0$] (d) at (5.16429,7.71958) {};
        \node[label=75: \scriptsize $c_0$] (e) at (5.29982,8.61056) {};
        \node[label=80: \scriptsize $d_0$] (f) at (6.85045,7.98503) {};
        \node[label=45: \scriptsize $e_0$] (g) at (8.0007,6.78946) {};
        \node[label=: \scriptsize $f_0$] (h) at (7.24597,6.30087) {};
        \node[label=200: \scriptsize $g_0$] (i) at (6.48814,5.8393) {};
        \node[label=240: \scriptsize $h_0$] (j) at (5.83506,6.49446) {};

        \node[label=left: \scriptsize $a_1$] (k) at (6.8212,4.95686) {};
        \node[label=-30: \scriptsize $b_1$] (l) at (7.70558,5.02995) {};
        \node[label=0: \scriptsize $c_1$] (m) at (8.59221,5.2093) {};
        \node[label=0: \scriptsize $d_1$] (n) at (8.4927,3.56366) {};
        \node[label=0: \scriptsize $e_1$] (o) at (7.75656,2.09322) {};
        \node[label=15: \scriptsize $f_1$] (p) at (7.05153,2.65946) {};
        \node[label=150: \scriptsize $g_1$] (q) at (6.3364,3.19807) {};
        \node[label=177: \scriptsize $h_1$] (r) at (6.76615,4.03313) {};

        \node[label=: \scriptsize $a_2$] (s) at (5.61275,2.59434) {};
        \node[label=240: \scriptsize $b_2$] (t) at (6.11436,1.86271) {};
        \node[label=270: \scriptsize $c_2$] (u) at (6.42685,1.00313) {};
        \node[label=270: \scriptsize $d_2$] (v) at (4.75489,0.55661) {};
        \node[label=270: \scriptsize $e_2$] (w) at (3.05969,0.85122) {};
        \node[label=300: \scriptsize $f_2$] (z) at (3.32663,1.73323) {};
        \node[label=: \scriptsize $g_2$] (a1) at (3.72368,2.5231) {};
        \node[label=: \scriptsize $h_2$] (b1) at (4.66909,2.3557) {};

        \node[label=80: \scriptsize $a_3$] (c1) at (2.92294,3.07133) {};
        \node[label=180: \scriptsize $b_3$] (d1) at (2.28152,2.47075) {};
        \node[label=180: \scriptsize $c_3$] (e1) at (1.62628,1.83651) {};
        \node[label=180: \scriptsize $d_3$] (f1) at (0.74308,3.29242) {};
        \node[label=180: \scriptsize $e_3$] (g1) at (0.53006,4.95134) {};
        \node[label=225: \scriptsize $f_3$] (h1) at (1.43178,4.95134) {};
        \node[label=0: \scriptsize $g_3$] (i1) at (2.30508,4.80991) {};
        \node[label=10: \scriptsize $h_3$] (j1) at (2.43429,3.88599) {};

        \node[label=340: \scriptsize $a_4$] (k1) at (2.57786,5.69689) {};
        \node[label=: \scriptsize $b_4$] (l1) at (1.77544,6.07724) {};
        \node[label=125: \scriptsize $c_4$] (m1) at (1.00125,6.54349) {};
        \node[label=125: \scriptsize $d_4$] (n1) at (2.09134,7.83526) {};
        \node[label=125: \scriptsize $e_4$] (o1) at (3.62845,8.55633) {};
        \node[label=180: \scriptsize $f_4$] (p1) at (3.81827,7.68273) {};
        \node[label=273: \scriptsize $g_4$] (q1) at (4.04308,6.81674) {};
        \node[label=320: \scriptsize $h_4$] (r1) at (3.19226,6.40904) {};

  		\foreach \from/\to in {} 
            \draw (\from) -- (\to);

        \draw[red] (a) -- (b);
        \draw[line width = 1.5, color = red] (a) -- (e);
        \draw[line width = 1.5, color = red] (a) -- (q1);
        \draw[red] (b) -- (o1);
        \draw[blue] (b) -- (c);
        \draw[line width = 1.5, color = red] (g) -- (k);
        \draw[red] (i) -- (m);
        \draw[line width = 1.5, color = red] (q) -- (u);
        \draw[red] (s) -- (o);
        \draw[red] (w) -- (c1);
        \draw[line width = 1.5, color = red] (a1) -- (e1);
        \draw[red] (g1) -- (k1);
        \draw[line width = 1.5, color = red] (m1) -- (i1);

        \draw[line width = 1.5, color = red] (d) -- (e);
        \draw[red] (d) -- (c);
        \draw[blue] (f) -- (j);
        \draw[line width = 1.5, color = red] (g) -- (h);
        \draw[blue] (h) -- (i);
        \draw[blue] (e) to [bend left = 10] (f);
        \draw[red] (f) to [bend left = 10] (g);
        \draw[line width = 1.5, color = red]  (d) to [bend left = 10] (h);
        \draw[blue] (c) to [bend left = 10] (j);
        \draw[blue]  (j) to [bend left = 10] (i);
        
        \draw[blue] (k) -- (l);
        \draw[red] (l) -- (m);
        \draw[red] (r) -- (n);
        \draw[blue] (q) -- (p);
        \draw[blue] (p) -- (o);
        \draw[red]  (m) to [bend left = 10] (n);
        \draw[blue] (n) to [bend left = 10] (o);
        \draw[blue] (l) to [bend left = 10] (p);
        \draw[line width = 1.5, color = red]  (k) to [bend left = 10] (r);
        \draw[line width = 1.5, color = red]  (r) to [bend left = 10] (q);

        \draw[blue] (s) -- (t);
        \draw[red] (t) -- (u);
        \draw[line width = 1.5, color = red] (b1) -- (v);
        \draw[blue] (a1) -- (z);
        \draw[blue] (z) -- (w);
        \draw[red]  (s) to [bend left = 10] (b1);
        \draw[line width = 1.5, color = red]  (b1) to [bend left = 10] (a1);
        \draw[blue] (t) to [bend left = 10] (z);
        \draw[line width = 1.5, color = red]  (u) to [bend left = 10] (v);
        \draw[blue] (v) to [bend left = 10] (w);
        
        \draw[blue] (c1) -- (d1);
        \draw[red] (d1) -- (e1);
        \draw[line width = 1.5, color = red] (f1) -- (j1);
        \draw[blue] (i1) -- (h1);
        \draw[blue] (h1) -- (g1);
        \draw[red]  (c1) to [bend left = 10] (j1);
        \draw[line width = 1.5, color = red]  (j1) to [bend left = 10] (i1);
        \draw[blue]  (d1) to [bend left = 10] (h1);
        \draw[line width = 1.5, color = red]  (e1) to [bend left = 10] (f1);
        \draw[blue] (f1) to [bend left = 10] (g1);

        \draw[blue] (k1) -- (l1);
        \draw[red] (l1) -- (m1);
        \draw[line width = 1.5, color = red] (r1) -- (n1);
        \draw[blue] (q1) -- (p1);
        \draw[blue] (p1) -- (o1);
        \draw[red] (k1) to [bend left = 10] (r1);
        \draw[line width = 1.5, color = red]  (r1) to [bend left = 10] (q1);
        \draw[blue] (l1) to [bend left = 10] (p1);
        \draw[line width = 1.5, color = red]  (m1) to [bend left = 10] (n1);
        \draw[blue] (n1) to [bend left = 10] (o1);
        
  		\end{tikzpicture}   
  	\end{center}
  	\caption{A $2LI$-coloring of the snark $BF_5$. Thick red edges highlight the cycle $qc_0b_0f_0e_0a_1h_1g_1c_2d_2h_2g_2\ldots c_4d_4h_4g_4q$.}
    	\label{fig: blanusafirstbf5}
  \end{figure}

Now, suppose \(k\geq 1\).
For \(i\geq 1\), we color the edges $b_ic_i$, $c_id_i$, $a_ih_i$, $d_ih_i$, and $g_ih_i$
with color \(1\), and color the edges $a_ib_i$, $b_if_i$, $f_ig_i$, $e_if_i$, and $d_ie_i$ with color \(2\). 
Observe that so far, for \(i\geq 1\), we have \(d_1(a_i) = 1\), \(d_1(c_i) = 2\), \(d_1(e_i) = 0\), and \(d_1(g_i) = 1\).
Thus, since $d_1(e_0)= 2\neq d_1(a_1)$, $d_1(g_0) = 0 \neq d_1(c_1) $, $d_1(g_{i-1}) \neq  d_1(c_i)$, and $d_1(e_{i-1}) \neq d_1(a_i)$, we can color the edges $g_{i-1}c_i$ and $e_{i-1}a_i$ with color \(1\), while preserving the local irregularity. 
Finally, we color the edges $pe_k$, $qg_k$ with color \(1\) (see Figure~\ref{fig: blanusafirstbf5}). 
Note that 
the subgraph induced by color \(1\) is the graph obtained from a cycle of length \(8 + 4(k-1)\)
of the form \(qc_0b_0f_0e_0a_1h_1g_1 c_2d_2h_2g_2 \cdots c_id_ih_ig_i \cdots q\)
by adding small trees (either single edges, paths of length 2, or the graph obtained from \(K_{1,3}\) by subdividing one edge) at the vertices \(q\), \(b_0\), \(e_0\), \(h_1\), and \(c_i\), \(h_i\) for \(i \geq 2\), each of which appears at distance 2 from the previous vertex; and
each component of the subgraph induced by color \(2\) is a graph obtained from \(K_{1,3}\) by subdividing at least two edges precisely once.
Since these graphs are locally irregular, this gives the desired coloring.
\end{proof}

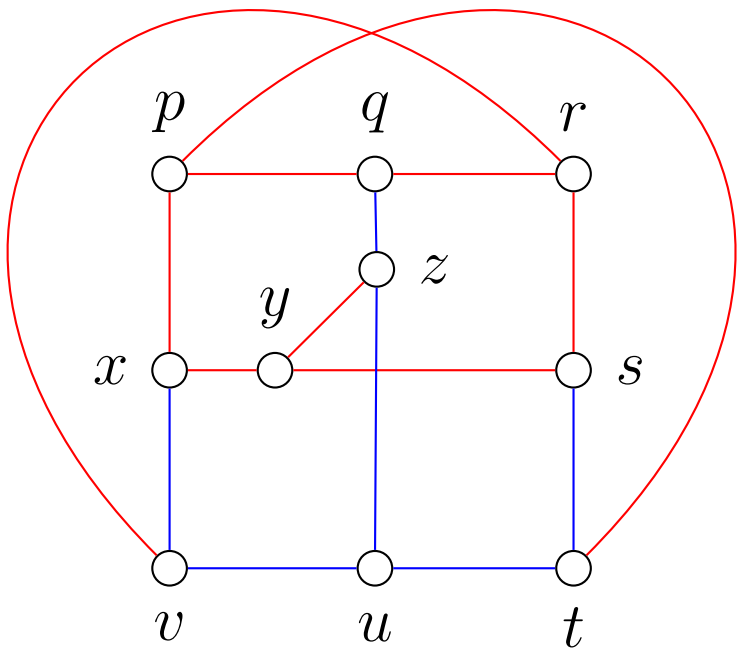
\begin{figure}[h]
  	\begin{center}
  		\begin{tikzpicture}
  		[scale=1]   
  		\tikzstyle{every node}=[circle, draw, fill=none,
  		inner sep=2.3pt, minimum width=2.3pt]
  		
  		\node[label=: $p$ ]  (a) at  (1.78113,3.51224) {};
  		\node[label=: $q$ ]  (b) at  (3.13932,3.51224) {};
  		\node[label=: $r$ ]  (c) at  (4.45285,3.51224) {};
  		\node[label=right: $z$ ]  (d) at  (3.15145,2.88165) {};
  		\node[label=left: $x$ ]  (e) at  (1.78113,2.21468) {};
  		\node[label=: $y$ ]  (f) at (2.47842,2.21468)  {};
  		\node[label=right: $s$ ]  (g) at  (4.45285,2.21468) {};
  		\node[label=below: $v$ ]  (h) at (1.78113,0.905)  {};
  		\node[label=below: $u$ ]  (i) at  (3.13932,0.905) {};
  		\node[label=below: $t$ ]  (j) at  (4.45285,0.905) {};

  		\draw[red]  (a) -- (b);
  		\draw[red]  (b) -- (c);
  		\draw[red]  (c) -- (g);
  		\draw[red]  (a) -- (e);
  		\draw[red]  (e) -- (f);
  		\draw[red]  (f) -- (d);
  		\draw[red]  (f) -- (g);
  		
  		\draw[blue]  (e) -- (h);
  		\draw[blue]  (i) -- (h);
  		\draw[blue]  (i) -- (j);
  		\draw[blue]  (i) -- (d);
  		\draw[blue]  (g) -- (j);
  		\draw[blue]  (b) -- (d);
  		
        \path[red] (a) edge [out = 45, in = 45, distance = 35mm] (j);
        \path[red] (c) edge [out = 135, in = 135, distance = 35mm] (h);
  		
  		\end{tikzpicture}   
  	\end{center}
  	\caption{A $2LI$-coloring of the snark $BS_0$.} 
  	\label{snarkbs0}
  \end{figure}

Now we show how to color the graphs in the family \blanusa{} \(2\).
Let $k$ be a positive integer. 
The snark of the family \emph{\blanusa{} $2$} of order $k$, denoted by $BS_k$, is a graph with $8k + 10$ vertices, obtained as follows.
Let \(BS_0\) be the Petersen graph, and observe that \(BS_0\) can be obtained from 
the path \(pqrstuvxyz\) by adding the edges \(pt\), \(px\), \(qz\), \(rv\), \(sy\), and \(uz\) (see Figure~\ref{snarkbs0}).
If \(k\geq 1\), we consider the Petersen blocks \(P_1,\ldots,P_k\) whose vertices are labeled as in family \blanusa{} \(1\) (see Figure~\ref{fig:petersenblock&snarkbf0}\subref{fig:petersenblock}).
Then \(BS_k\) is obtained from \(BS_0\) (labeled as above) and \(\bigcup_{i=1}^k P_i\) by
removing the edges \(pt\) and \(rv\), 
adding the edges \(ta_0,vc_0, pe_k,rg_k\),
and adding, for each \(i\geq 1\), the edges \(g_{i-1}c_i,e_{i-1}a_i\),
similarly as in the construction of the graphs in family \blanusa{} 1.

\vspace{-1.5cm}

\begin{theorem}\label{theorem:blanusa2snark2LI}
    If $G$ is a snark of the family \blanusa{} $2$, then $\chi'_{irr}(G) = 2$.
\end{theorem}

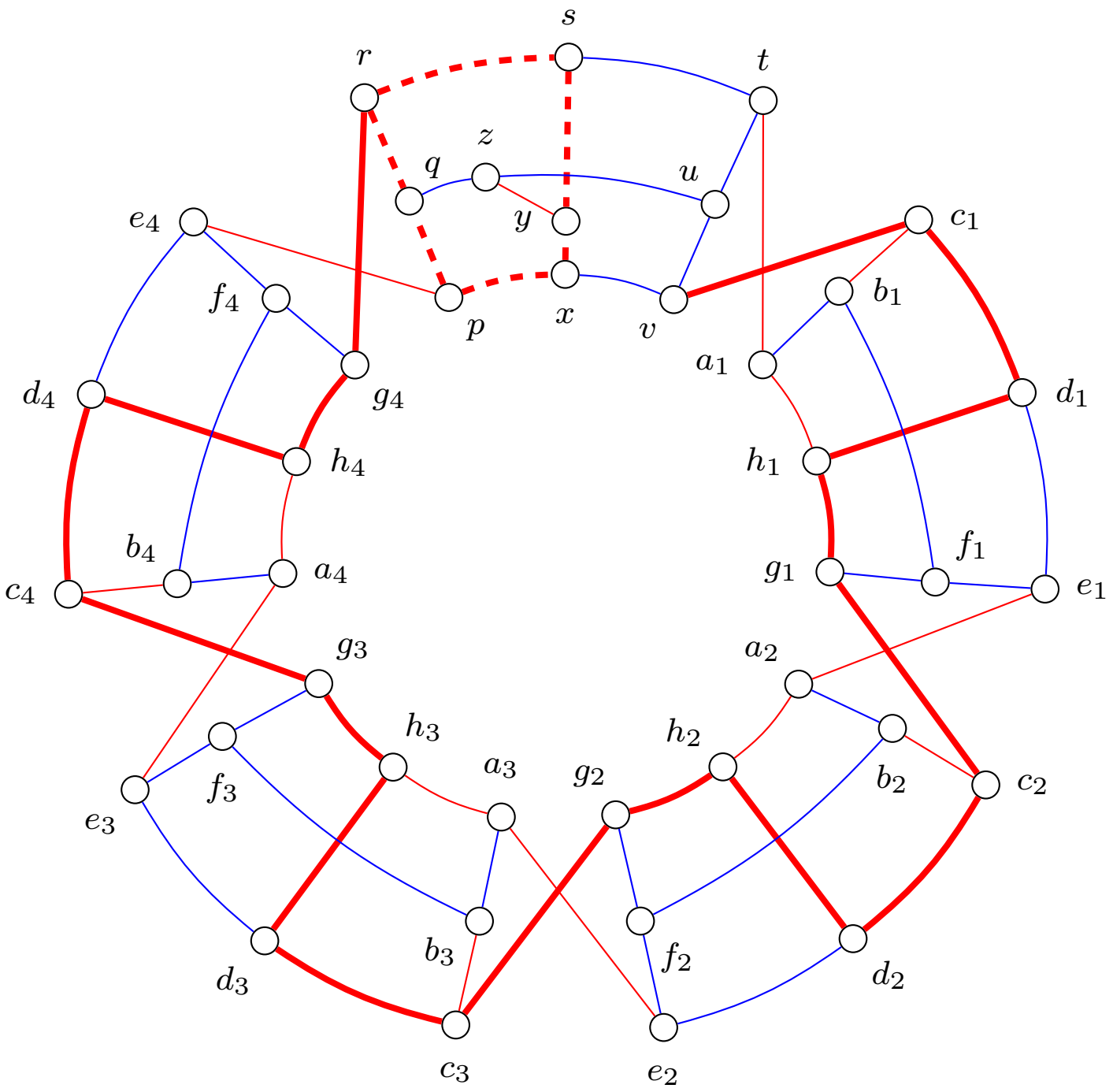
\begin{figure}[h]
  	\begin{center}
  		\begin{tikzpicture}
  		[scale=0.9,auto=left]   
  		\tikzstyle{every node}=[circle, draw, fill=none,
  		inner sep=2.3pt, minimum width=2.3pt]


  		\node[label=: \scriptsize $r$] (a) at (3.44019,9.21398) {}; 
        \node[label=: \scriptsize $s$] (b) at (5.34497,9.59225) {}; 
        \node[label=: \scriptsize $t$] (c) at (7.15995,9.18742) {}; 
        \node[label=120: \scriptsize $u$] (d) at (6.7113,8.21882) {}; 
        \node[label=240: \scriptsize $v$] (e) at (6.325258280919541,7.330975137325569) {}; 
        \node[label=below: \scriptsize $x$] (f) at (5.31174,7.56626) {}; 
        \node[label=300: \scriptsize $p$] (g) at (4.22683,7.35108) {}; 
        \node[label=75: \scriptsize $q$] (h) at (3.85822,8.24948) {}; 
        \node[label=: \scriptsize $z$] (i) at (4.57042,8.47287) {}; 
        \node[label=left: \scriptsize $y$] (j) at (5.31978,8.06196) {}; 

        \node[label=left: \scriptsize $a_1$] (k) at (7.15436,6.72293) {}; 
        \node[label=0: \scriptsize $b_1$] (l) at (7.86696,7.40852) {}; 
        \node[label=right: \scriptsize $c_1$] (m) at (8.61043,8.07473) {}; 
        \node[label=right: \scriptsize $d_1$] (n) at (9.57551,6.46359) {}; 
        \node[label=right: \scriptsize $e_1$] (o) at (9.78937,4.63152) {}; 
        \node[label=45: \scriptsize $f_1$] (p) at (8.76481,4.69651) {}; 
        \node[label=left: \scriptsize $g_1$] (q) at (7.78278,4.79121) {}; 
        \node[label=left: \scriptsize $h_1$] (r) at (7.6587,5.8255) {}; 

        \node[label=145: \scriptsize $a_2$] (s) at (7.49078,3.74449) {}; 
        \node[label=270: \scriptsize $b_2$] (t) at (8.36551,3.33183) {}; 
        \node[label=right: \scriptsize $c_2$] (u) at (9.2367,2.80466) {}; 
        \node[label=315: \scriptsize $d_2$] (v) at (7.99812,1.37062) {}; 
        \node[label=below: \scriptsize $e_2$] (w) at (6.23124,0.54256) {}; 
        \node[label=315: \scriptsize $f_2$] (z) at (6.01428,1.53484) {}; 
        \node[label=95: \scriptsize $g_2$] (a1) at (5.78365,2.52592) {}; 
        \node[label=145: \scriptsize $h_2$] (b1) at (6.78381,2.97288) {}; 

        \node[label=: \scriptsize $a_3$] (c1) at (4.716,2.50525) {}; 
        \node[label=200: \scriptsize $b_3$] (d1) at (4.51206,1.53397) {}; 
        \node[label=below: \scriptsize $c_3$] (e1) at (4.2916,0.56595) {}; 
        \node[label=250: \scriptsize $d_3$] (f1) at (2.50887,1.35069) {}; 
        \node[label=225: \scriptsize $e_3$] (g1) at (1.29937,2.75979) {}; 
        \node[label=270: \scriptsize $f_3$] (h1) at (2.11393,3.25698) {}; 
        \node[label=45: \scriptsize $g_3$] (i1) at (3.01283,3.74956) {}; 
        \node[label=75: \scriptsize $h_3$] (j1) at (3.70672,2.97058) {}; 

        \node[label=right: \scriptsize $a_4$] (k1) at (2.6782,4.77703) {}; 
        \node[label=135: \scriptsize $b_4$] (l1) at (1.69276,4.68171) {}; 
        \node[label=left: \scriptsize $c_4$] (m1) at (0.6787,4.58365) {}; 
        \node[label=left: \scriptsize $d_4$] (n1) at (0.89135,6.44677) {}; 
        \node[label=left: \scriptsize $e_4$] (o1) at (1.84487,8.05486) {}; 
        \node[label=180: \scriptsize $f_4$] (p1) at (2.61523,7.34246) {}; 
        \node[label=-45: \scriptsize $g_4$] (q1) at (3.3507,6.72124) {}; 
        \node[label=right: \scriptsize $h_4$] (r1) at (2.80533,5.82006) {}; 
        
  		\foreach \from/\to in {} 
            \draw (\from) -- (\to);

        \draw[line width = 1.5, color = red, dashed] (a) to [bend left = 10] (b);
        \draw[line width = 1.5, color = red, dashed] (a) -- (h);
        \draw[blue] (b) to [bend left = 10] (c);
        \draw[line width = 1.5, color = red, dashed] (b) -- (j);
        \draw[blue] (c) -- (d);
        \draw[blue] (i) to [bend left = 10] (d);
        \draw[blue] (d) -- (e);
        \draw[blue] (f) to [bend left = 10] (e);
        \draw[line width = 1.5, color = red, dashed] (f) -- (j);
        \draw[line width = 1.5, color = red, dashed] (g) to [bend left = 10] (f);
        \draw[line width = 1.5, color = red, dashed] (g) -- (h);
        \draw[blue] (h) to [bend left = 10] (i);
        \draw[red] (i) -- (j);

        \draw[line width = 1.5, color = red] (m) to [bend left = 10] (n);
        \draw[red] (m) -- (l);
        \draw[blue] (n) to [bend left = 10] (o);
        \draw[line width = 1.5, color = red] (n) -- (r);
        \draw[blue] (o) -- (p);
        \draw[blue] (l) to [bend left = 10] (p);
        \draw[blue] (p) -- (q);
        \draw[line width = 1.5, color = red] (r) to [bend left = 10] (q);
        \draw[red] (k) to [bend left = 10] (r);
        \draw[blue] (k) -- (l);

        \draw[red] (u) -- (t);
        \draw[line width = 1.5, color = red] (u) to [bend left = 10] (v);
        \draw[line width = 1.5, color = red] (v) -- (b1);
        \draw[blue] (v) to [bend left = 10] (w);
        \draw[blue] (w) -- (z);
        \draw[blue] (t) to [bend left = 10] (z);
        \draw[blue] (z) -- (a1);
        \draw[line width = 1.5, color = red] (b1) to [bend left = 10] (a1);
        \draw[red] (s) to [bend left = 10] (b1);
        \draw[blue] (s) -- (t);

        \draw[red] (e1) -- (d1);
        \draw[line width = 1.5, color = red] (e1) to [bend left = 10] (f1);
        \draw[blue] (f1) to [bend left = 10] (g1);
        \draw[line width = 1.5, color = red] (f1) -- (j1);
        \draw[blue] (g1) -- (h1);
        \draw[blue] (h1) -- (i1);
        \draw[blue] (d1) to [bend left = 10] (h1);
        \draw[line width = 1.5, color = red] (j1) to [bend left = 10] (i1);
        \draw[red] (c1) to [bend left = 10] (j1);
        \draw[blue] (d1) -- (c1);

        \draw[red] (m1) -- (l1);
        \draw[line width = 1.5, color = red] (m1) to [bend left = 10] (n1);
        \draw[blue] (n1) to [bend left = 10] (o1);
        \draw[line width = 1.5, color = red] (n1) -- (r1);
        \draw[blue] (o1) -- (p1);
        \draw[blue] (l1) to [bend left = 10] (p1);
        \draw[blue] (p1) -- (q1);
        \draw[line width = 1.5, color = red] (r1) to [bend left = 10] (q1);
        \draw[red] (k1) to [bend left = 10] (r1);
        \draw[blue] (k1) -- (l1);

        \draw[red] (c) -- (k);
        \draw[line width = 1.5, color = red] (e) -- (m);
        
        \draw[red] (o) -- (s);
        \draw[line width = 1.5, color = red] (q) -- (u);
        
        \draw[line width = 1.5, color = red] (a1) -- (e1);
        \draw[red] (w) -- (c1);
        
        \draw[red] (g1) -- (k1);
        \draw[line width = 1.5, color = red] (i1) -- (m1);
        
        \draw[line width = 1.5, color = red] (q1) -- (a);
        \draw[red] (o1) -- (g);
        \end{tikzpicture}   
  	\end{center}
  	\caption{A $2LI$-coloring of the snark $BS_5$. Thick red edges highlight the path $vc_1d_1h_1g_1\ldots c_4d_4h_4g_4r$, while thick dashed red edges highlight the $6$-cycle $rsyxpqr$.}
    	\label{fig:blanusasecondbs5}
  \end{figure}

\begin{proof}

We color $G$ as follows. 
The edges of the cycle \(pqrsyxp\) and the edge \(yz\) are colored with color \(1\),
and the edges \(st\), \(tu\), \(uz\), \(qz\), \(uv\) and \(vx\) are colored with color \(2\).
If \(k = 0\), then we color the edges \(pt\) and \(rv\) with color \(1\) (see Figure~\ref{snarkbs0}).
If $k\geq 1$, we use the same coloring of the family \blanusa{} \(1\) for the Petersen blocks \(P_1,\ldots, P_k\) 
and on the edges connecting them:
we color the edges $b_ic_i$, $c_id_i$, $a_ih_i$, $d_ih_i$, and $g_ih_i$ with color \(1\), 
and color the edges $a_ib_i$, $b_if_i$, $f_ig_i$, $e_if_i$, and $d_ie_i$ with color \(2\). 
Again, so far, for \(i\geq 1\), we have \(d_1(a_i) = 1\), \(d_1(c_i) = 2\), \(d_1(e_i) = 0\), and \(d_1(g_i) = 1\).
Then, since $d_1(t)\neq d_1(a_1)$, $d_1(c_1)\neq d_1(v)$, $d_1(g_{i-1})\neq d_1(c_i)$ and $d_1(e_{i-1})\neq d_1(a_i)$, we can color the edges $vc_1$ and $ta_1$, and edges that connect the blocks $g_{i-1}c_i, e_{i-1}a_i$ with color \(1\), while preserving the local irregularity. 
Finally, we color the edges $pe_k$, $rg_k$ with color \(1\) (see Figure~\ref{fig:blanusasecondbs5}). 
Note that the subgraph induced by color \(1\) is the graph obtained from a path of length \(1+ 4(k-1)\) of the form \(vc_1d_1h_1g_1\cdots c_id_ih_ig_i \cdots r\)
and the \(6\)-cycle \(pqrsyxp\) 
by adding small trees (either single edges or paths of length 2) at the vertices \(c_i\) and \(h_i\) for \(i \in [k]\),
and at \(p\) and \(y\);
and each component of the subgraph induced by color \(2\) is a graph obtained from \(K_{1,3}\)
by subdividing at least two edges precisely once. 
Since these graphs are locally irregular, this gives the desired coloring.
\end{proof}

\section{Conclusion}

In this paper we prove that cubic graphs in some special classes admit a $2LI$-coloring or $3LI$-coloring.
Theorem~\ref{theorem:disjointcycleslocallyirregularcoloring} may possibly be used to prove a more general result for cubic graphs,
or can be generalized for more general regular graphs.
In Table~\ref{tab:snarks-irregular-index} we present the number of snarks of order at most \(20\)
and with irregular chromatic index~\(2\) and~\(3\).
These results were obtained using Nauty~\cite{MCKAY201494}
and a backtracking algorithm in SageMath~\cite{sagemath}.

\begin{table}[ht]
  \centering
  \caption{Number of snarks on \(n \leq 20\) vertices according to their irregular chromatic index.}
  \label{tab:snarks-irregular-index}
  \begin{tabular}{c|c|c}
    \hline
    \(n\) & \(\chi'_{irr}(G) = 2\) & \(\chi'_{irr}(G) = 3\)\\
    \hline
    10 & 1 & 0\\
    12 & 1 & 0\\
    14 & 4 & 1\\
    16 & 24 & 2\\
    18 & 168 & 11\\
    20 & 1295 & 93\\
    \hline
  \end{tabular}
\end{table}

We observe that every snark in this range with irregular chromatic index~\(3\) has girth~\(3\),
i.e., that every snark of order at most \(20\) and girth at least~\(4\) has irregular chromatic index~\(2\).
We conjecture that this should hold for every snark with girth \(4\).
\begin{conjecture}\label{conj:ours}
  If \(G\) is a snark with girth at least \(4\),
  then \(\chi'_{irr}(G) = 2\).
\end{conjecture}
A first step towards Conjecture~\ref{conj:ours} may be to extend 
the results in this paper to snarks with a cyclic structure.
We note that, although Lu{\v{z}}ar, Macekov{\'a}, Rindo{\v{s}}ov{\'a}, Sot{\'a}k, Srokov{\'a}, and {\v{S}}torgel~\cite{luvzar2023locally}
found an infinite family of cubic graphs with irregular chromatic index~\(3\), 
this family does not contain snarks.

\section*{AI Disclosure Statement}

This is an AI-free project: no AI was used to develop ideas or solutions for any step of the proof
or for write the paper.
ChatGPT 6 was used to review the writing of the paper.

\bibliographystyle{abbrv}

\begin{thebibliography}{10}

\bibitem{baudon2015decomposing}
O.~Baudon, J.~Bensmail, J.~Przyby{\l}o, and M.~Wo{\'z}niak.
\newblock On decomposing regular graphs into locally irregular subgraphs.
\newblock {\em European Journal of Combinatorics}, 49:90--104, 2015.

\bibitem{bensmail2020decomposing}
J.~Bensmail, F.~Dross, and N.~Nisse.
\newblock Decomposing degenerate graphs into locally irregular subgraphs.
\newblock {\em Graphs and Combinatorics}, 36(6):1869--1889, 2020.

\bibitem{bondy2008graph}
J.~A. Bondy and U.~S.~R. Murty.
\newblock {\em Graph theory}.
\newblock Springer Publishing Company, Incorporated, 2008.

\bibitem{de2010colorac}
D.~S. de~Souza~Pereira.
\newblock {\em Coloração total de fam{\' i}lias de snarks}.
\newblock PhD thesis, Universidade Federal do Rio de Janeiro, 2010.

\bibitem{fulkerson1971blocking}
D.~R. Fulkerson.
\newblock Blocking and anti-blocking pairs of polyhedra.
\newblock {\em Mathematical programming}, 1:168--194, 1971.

\bibitem{isaacs1975infinite}
R.~Isaacs.
\newblock Infinite families of nontrivial trivalent graphs which are not tait
  colorable.
\newblock {\em The American Mathematical Monthly}, 82(3):221--239, 1975.

\bibitem{jaeger1985survey}
F.~Jaeger.
\newblock A survey of the cycle double cover conjecture.
\newblock In {\em North-Holland Mathematics Studies}, volume 115, pages 1--12.
  Elsevier, 1985.

\bibitem{junger1985partitioning}
M.~J{\"u}nger, G.~Reinelt, and W.~R. Pulleyblank.
\newblock On partitioning the edges of graphs into connected subgraphs.
\newblock {\em Journal of Graph Theory}, 9(4):539--549, 1985.

\bibitem{karonski2004edge}
M.~Karo{\'n}ski, T.~{\L}uczak, and A.~Thomason.
\newblock Edge weights and vertex colours.
\newblock {\em Journal of Combinatorial Theory Series B}, 91(1):151--157, 2004.

\bibitem{keusch2024solution}
R.~Keusch.
\newblock A solution to the 1-2-3 conjecture.
\newblock {\em Journal of Combinatorial Theory, Series B}, 166:183--202, 2024.

\bibitem{lintzmayer2021decomposing}
C.~N. Lintzmayer, G.~O. Mota, and M.~Sambinelli.
\newblock Decomposing split graphs into locally irregular graphs.
\newblock {\em Discrete Applied Mathematics}, 292:33--44, 2021.

\bibitem{loupekine1995approaches}
F.~Loupekine.
\newblock {\em Approaches to the four colour theorem}.
\newblock Open University (United Kingdom), 1995.

\bibitem{luvzar2023locally}
B.~Lu{\v{z}}ar, M.~Macekov{\'a}, S.~Rindo{\v{s}}ov{\'a}, R.~Sot{\'a}k,
  K.~Srokov{\'a}, and K.~{\v{S}}torgel.
\newblock Locally irregular edge-coloring of subcubic graphs.
\newblock {\em Discrete Applied Mathematics}, 339:136--148, 2023.

\bibitem{luvzar2018new}
B.~Lu{\v{z}}ar, J.~Przyby{\l}o, and R.~Sot{\'a}k.
\newblock New bounds for locally irregular chromatic index of bipartite and
  subcubic graphs.
\newblock {\em Journal of Combinatorial Optimization}, 36:1425--1438, 2018.

\bibitem{MCKAY201494}
B.~D. McKay and A.~Piperno.
\newblock Practical graph isomorphism, ii.
\newblock {\em Journal of Symbolic Computation}, 60:94--112, 2014.

\bibitem{openai2026}
{OpenAI}.
\newblock A proof of the cycle double cover conjecture.
\newblock
  \url{https://cdn.openai.com/pdf/04d1d1e4-bc75-476a-97cf-49055cd98d31/cdc_proof.pdf},
  2026.

\bibitem{pereira2021decomposiccao}
W.~D.~L. Pereira.
\newblock Decomposi{\c{c}}{\~a}o de grafos em subgrafos localmente irregulares.
\newblock Master's thesis, Universidade Federal do Rio de Janeiro, 2021.

\bibitem{przybylo2015decomposing}
J.~Przyby{\l}o.
\newblock On decomposing graphs of large minimum degree into locally irregular
  subgraphs.
\newblock {\em arXiv preprint arXiv:1508.01129}, 2015.

\bibitem{przybylo2024decomposability}
J.~Przyby{\l}o.
\newblock Decomposability of regular graphs to $4 $ locally irregular
  subgraphs.
\newblock {\em arXiv preprint arXiv:2402.18739}, 2024.

\bibitem{sedlar2021remarks}
J.~Sedlar and R.~{\v{S}}krekovski.
\newblock Remarks on the local irregularity conjecture.
\newblock {\em Mathematics}, 9(24):3209, 2021.

\bibitem{sagemath}
{The Sage Developers}.
\newblock {\em {S}ageMath, the {S}age {M}athematics {S}oftware {S}ystem
  ({V}ersion x.y.z)}, 2021.
\newblock {\tt https://www.sagemath.org}.

\bibitem{watkins1991survey}
J.~Watkins and R.~Wilson.
\newblock A survey of snarks, graph theory, combinatorics, and applications.
  vol. 2 (kalamazoo, 1988), 1991.

\bibitem{watkins1983construction}
J.~J. Watkins.
\newblock On the construction of snarks.
\newblock {\em Ars Combin}, 16:111--124, 1983.

\bibitem{watkins1989snarks}
J.~J. Watkins.
\newblock Snarks.
\newblock {\em Annals of the New York Academy of Sciences}, 576(1):606--622,
  1989.

\bibitem{zhang1997integer}
C.-Q. Zhang.
\newblock {\em Integer flows and cycle covers of graphs}, volume 205.
\newblock CRC Press, 1997.

\end{thebibliography}

\end{document}